\documentclass[11pt,reqno]{amsart}
\usepackage[margin=2.6cm]{geometry}
\usepackage{amsmath,amssymb,amsthm,mathtools}
\usepackage[backend=biber,style=numeric,sorting=nyt,maxbibnames=99,giveninits=true]{biblatex}
\renewbibmacro{in:}{}
\DefineBibliographyStrings{english}{page = {}, pages = {}}
\DeclareFieldFormat[article,inproceedings,incollection,unpublished]{title}{#1}
\usepackage[colorlinks=true,linkcolor=blue,citecolor=blue,urlcolor=blue,hypertexnames=false]{hyperref}
\usepackage{bookmark}
\newtheorem{theorem}{Theorem}[section]
\newtheorem{lemma}[theorem]{Lemma}
\newtheorem{proposition}[theorem]{Proposition}
\newtheorem{corollary}[theorem]{Corollary}

\theoremstyle{definition}

\theoremstyle{remark}
\newtheorem{remark}[theorem]{Remark}
\newtheorem{example}[theorem]{Example}

\newcommand{\R}{\mathbb R}
\renewcommand{\S}{\mathbb{S}}
\newcommand{\Ric}{\mathrm{Ric}}
\newcommand{\CD}{\mathrm{CD}}

\newcommand{\rd}{\mathrm d}
\newcommand{\dmu}{\,\rd\mu}
\newcommand{\abs}[1]{\lvert#1\rvert}
\newcommand{\bigabs}[1]{\bigl\lvert#1\bigr\rvert}
\newcommand{\norm}[1]{\lVert#1\rVert}
\newcommand{\inner}[2]{\langle#1,#2\rangle}
\DeclareSymbolFont{fintsymbols}{U}{esint}{m}{n}
\DeclareMathSymbol{\fintop}{\mathop}{fintsymbols}{'037}
\newcommand{\fint}{\fintop\nolimits}

\DeclareMathOperator{\divg}{div}

\DeclareMathOperator{\Lip}{Lip}

\def\Xi{\Theta}

\ExplSyntaxOn
\newcommand{\eq}[1]{
  \tl_if_in:nnTF {#1} {\label}
    {\begin{equation}\allowdisplaybreaks\begin{alignedat}{2} #1 \end{alignedat}\end{equation}}
    {\begin{equation*}\allowdisplaybreaks\begin{alignedat}{2} #1 \end{alignedat}\end{equation*}}
}
\ExplSyntaxOff
\allowdisplaybreaks
\numberwithin{equation}{section}

\title[Gagliardo--Nirenberg under curvature--dimension conditions]{Sharp Gagliardo--Nirenberg inequalities\\ under curvature--dimension conditions}

\author{Guofang Wang}
\address{Albert-Ludwigs-Universit\"at Freiburg, Mathematisches Institut, Ernst-Zermelo-Str. 1, D-79104 Freiburg, Germany}
\email{guofang.wang@math.uni-freiburg.de}

\author{Mingwei Zhang}
\address{Wuhan University, School of Mathematics and Statistics, 430072 Wuhan, China and Albert-Ludwigs-Universit\"at Freiburg, Mathematisches Institut, Ernst-Zermelo-Str. 1, D-79104 Freiburg, Germany}
\email{zhangmwmath@whu.edu.cn}

\date{30 October 2026}

\begin{document}

\begin{abstract}
In \cite{WZ} we proved the sharp spherical Gagliardo--Nirenberg inequality on $\S^n$ ($n\ge2$)
\eq{
    \Big(\fint_{\S^n}\abs{\nabla u}^2+\frac{(n-1)^2}4\fint_{\S^n}u^2\Big)
    \Big(\fint_{\S^n}\abs{u}^{\frac{2n}{n-1}}\Big)^{\frac2n}
    \ge \frac{(n-1)^2}4\fint_{\S^n}\abs{u}^{\frac{2(n+1)}{n-1}}, 
}
which extends del Pino and Dolbeault's Euclidean version.
In this paper we first give an intrinsic proof by lifting functions from $\S^n$ to $\S^{n+2}$ and applying the sharp Sobolev inequality there. Moreover, every nonnegative critical point has the form $c(A+b\cdot\xi)^{-(n-1)/2}$ with $c>0$ and $A>\abs{b}$.
The results are extended to $\CD(K,N)$ manifolds. We prove the inequality with the optimal coefficient $K(N-1)/4$ and classify all nonnegative critical points. We also show  that the existence of nonconstant extremals implies that the manifold must be a round sphere, which is a characterization of the round sphere.
\end{abstract}

\maketitle

\section{Introduction}\label{s:intro}

The sharp Sobolev inequality on the unit round sphere $\S^n$, $n\ge3$, states that
\eq{\label{e:sob-intro}
    \fint_{\S^n}\abs{\nabla w}^2+\frac{n(n-2)}4\fint_{\S^n}w^2
    \ge \frac{n(n-2)}4\Big(\fint_{\S^n}\abs{w}^{\frac{2n}{n-2}}\Big)^{\frac{n-2}n},
}
 with quality if and only if  the functions $w(\xi)=c(1+b\cdot\xi)^{-(n-2)/2}$,  $c\in\R$, $b\in\R^{n+1}$ and $\abs{b}<1$ \cite{Aubin,Talenti,Obata,GidasSpruck}.
The same inequality holds on closed connected Riemannian manifolds with $\Ric\ge(n-1)g$ \cite{Ilias}, under the Bakry--\'Emery condition $\CD(n-1,n)$ for $n>2$ \cite{BakryLedoux}, \cite[Thm.~6.8.3]{BGL}, and on metric measure spaces with lower Ricci curvature bounds \cite{Profeta,CMgt,NobiliViolo}. The proofs use $\Gamma$-calculus, symmetrization via the L\'evy--Gromov inequality \cite{Gromov,Bayle,Milman,CMinv}, or localization \cite{CMgt}.

On $\R^n$, del Pino and Dolbeault \cite{DPD} determined the sharp constants in the Gagliardo--Nirenberg inequalities
\eq{\label{e:DPD}
    \norm{w}_{2p}\le C_{p,n}\norm{\nabla w}_2^{\theta}\norm{w}_{p+1}^{1-\theta},
    \qquad \theta\coloneqq\frac{n(p-1)}{p(n+2-(n-2)p)},
}
where $1<p<\frac n{n-2}$ for $n\ge3$ and $1<p<\infty$ for $n=2$. The extremals are the translates, dilates and multiples of $(1+\abs{x}^2)^{-1/(p-1)}$. These inequalities arise in fast diffusion. They give the logarithmic Sobolev inequality as $p\downarrow1$ and, for $n\ge3$, the Sobolev inequality at $p=\frac n{n-2}$. 

For $p=\frac{n+1}{n-1}$, Bakry observed that \eqref{e:DPD} follows from the sharp Sobolev inequality on $\R^{n+2}$ applied to $(h(x)+\abs{y}^2)^{-n/2}$, $y\in\R^2$, where $w=h^{-(n-1)/2}$ \cite[remark after Thm.~4]{CENV}, \cite[\textsection6.10]{BGL}, \cite[Prop.~2.1]{CarlenFigalli}. Weighted Sobolev inequalities on a half-space extend this argument to continuous dimensions \cite[pp.~322--323]{BGL}, \cite[Thm.~3.1]{Nguyen15}. See also \cite{Seuffert,BDNS}. Case interpreted the sharp constants as weighted Yamabe constants \cite{Case13,Case15} and gave a geometric version of Bakry's construction on products $M\times\R^{2m}$ \cite[\textsection8]{Case15}. For extensions to noncompact manifolds with nonnegative Ricci curvature and Euclidean volume growth, see \cite{BalKri,Kristaly}. Catino, Monticelli and Roncoroni \cite{CMR} recently showed that among complete noncompact manifolds with $\Ric\ge0$, only $\R^n$ admits a positive critical point of the del Pino--Dolbeault quotient.

In our work on the sharp curl--Sobolev inequality, we used \eqref{e:DPD} to prove the following estimate \cite[Thm.~3.2]{WZ}. For $n\ge2$ and $u\in C^\infty(\S^n)$,
\eq{\label{e:WZ}
    \frac{(n-1)^2}{4}\,\omega_n^{\frac2n}\int_{\S^n}\abs{u}^{\frac{2(n+1)}{n-1}}
    \le \Big(\int_{\S^n}\abs{u}^{\frac{2n}{n-1}}\Big)^{\frac2n}
    \int_{\S^n}\Big(\abs{\nabla u}^2+\frac{(n-1)^2}{4}u^2\Big),
}
where $\omega_n\coloneqq\abs{\S^n}$ is the volume of the unit sphere. The exponents correspond to $p=\frac{n+1}{n-1}$ in \eqref{e:DPD}, and the extremals have weight $\frac{n-1}2$ instead of the Yamabe weight $\frac{n-2}2$. 
The proof of \eqref{e:WZ} in \cite{WZ} is "extrinsic", in the sense that 
it  uses stereographic projection and averages the Euclidean inequality for a function and its Kelvin transform.

In this paper we first give an  ''intrinsic'' proof of \eqref{e:WZ} by a spherical lift and classify all nonnegative critical points of the quotient. 
We then apply the same argument to obtain   a sharp Gagliardo--Nirenberg 
inequality under a positive curvature--dimension condition.

For $N>1$, set
\eq{\label{e:aqr}
    \kappa\coloneqq\frac{N-1}2,\qquad r\coloneqq\frac{2N}{N-1},\qquad q\coloneqq\frac{2(N+1)}{N-1}.
}
Then $\kappa r=N$ and $q=2+2r/N$. In particular, the following inequalities are scaling-invariant.

\begin{theorem}\label{t:sphere}
Let $n\ge2$ and take $N=n$ in \eqref{e:aqr}. We have\par\nobreak
(i) Every $u\in H^1(\S^n)$ satisfies
\eq{\label{e:GNsphere}
    \Big(\fint_{\S^n}\abs{\nabla u}^2+\kappa^2\fint_{\S^n}u^2\Big)
    \Big(\fint_{\S^n}\abs{u}^r\Big)^{2/n}
    \ge \kappa^2\fint_{\S^n}\abs{u}^q.
}

(ii) 
A function $u\ne0$ attains equality in \eqref{e:GNsphere} if and only if
\eq{\label{bubble0}
    u(\xi)=c(A+b\cdot\xi)^{-\kappa}
}
for some $c\ne0$, $b\in\R^{n+1}$ and $A>\abs{b}$.

(iii) If  $f\in H^1(\S^n)$ is a nonzero, nonnegative critical point of
\eq{
    Q(u)\coloneqq\frac{\big(\fint_{\S^n}\abs{\nabla u}^2+\kappa^2\fint_{\S^n}u^2\big)\big(\fint_{\S^n}\abs{u}^r\big)^{2/n}}{\fint_{\S^n}\abs{u}^q},
}
then $f$ has the form \eqref{bubble0}. In particular, $f$ is a minimizer of $Q$.
\end{theorem}

Parts (i) and (ii) recover \cite[Thm.~3.2]{WZ}. Part (iii) gives the classification for arbitrary nonnegative critical points, which, to our knowledge, is new. The functional $Q$ is the weighted Yamabe quotient of $(\S^n,g_{\S^n},\rd V)$ with dimensional parameter $m=1$ in the sense of \cite{Case15}. Thus (iii) answers Case's question about positive critical points \cite[Conj.~1.5]{Case15} for $m=1$ on the round sphere. Theorem~\ref{t:CD} (iii) below gives the corresponding answer on closed Einstein manifolds of positive scalar curvature, by taking $N=n$.

We then generalize Theorem~\ref{t:sphere} to weighted Riemannian manifolds. Let $(M^n,g)$, $n\ge2$, be a closed connected Riemannian manifold. Given $\varphi\in C^\infty(M)$, let $\rd\mu\coloneqq e^{-\varphi}\rd V_g/\int_M e^{-\varphi}\rd V_g$. Define the weighted Laplacian by
\eq{
    L\coloneqq\Delta-\inner{\nabla\varphi}{\nabla\,\cdot\,}.
}
It is $L^2(\mu)$ self-adjoint. For $N>n$, the Bakry--\'Emery Ricci tensor is defined by
\eq{
    \Ric_{\varphi,N}\coloneqq\Ric+\nabla^2\varphi-\frac{1}{N-n}\,\rd\varphi\otimes\rd\varphi.
}
For $N=n$, we require $\varphi$ to be constant and put $\Ric_{\varphi,n}\coloneqq\Ric$. The so-called curvature--dimension condition $\CD(K,N)$ is $\Ric_{\varphi,N}\ge Kg$.

\begin{theorem}\label{t:CD}
Let $(M^n,g,\mu)$ be a closed connected weighted manifold. Suppose that $\CD(K,N)$ holds with $K>0$ and $N\ge n\ge2$, and let $\kappa,r,q$ be given as in \eqref{e:aqr}. Then

(i) Every $u\in H^1(M)$ satisfies
\eq{\label{e:GNKN}
    \Big(\int_M\abs{\nabla u}^2\dmu+\frac{K(N-1)}4\int_Mu^2\dmu\Big)
    \Big(\int_M\abs{u}^r\dmu\Big)^{\frac{2}{N}}
    \ge \frac{K(N-1)}4\int_M\abs{u}^q\dmu.
}

(ii) Every nonzero constant attains equality in \eqref{e:GNKN}. A nonconstant $u$ attains equality if and only if $N=n$, $(M,g)$ is isometric to the round sphere $\S^n(R)$ of radius $R\coloneqq\sqrt{(n-1)/K}$, and, under this isometry, $u$ has the form 
\eq{
    u(x)=c(A+b\cdot x/R)^{-\kappa}
}
for some $c\ne0$, $b\in\R^{n+1}$ and $A>\abs{b}>0$.

(iii) Every nonnegative, nonzero critical point of the quotient associated with \eqref{e:GNKN} is either constant or one of the extremals in (ii). In particular, for $N>n$ 
only constants can be  nonnegative critical points. 
\end{theorem}

Note that by H\"older's inequality $\int\abs{u}^r\le(\int u^2)^{1/2}(\int\abs{u}^q)^{1/2}$ and Jensen's inequality $(\int u^2)^{q/2}\le\int\abs{u}^q$, which is strict for nonconstant $\abs{u}$, each nonconstant extremal $u$ satisfies the strict estimate
 \eq{
     \int\abs{u}^q\,\rd\mu > \Big(\int u^2\,\rd\mu\Big)\Big(\int\abs{u}^r\,\rd\mu\Big)^{\frac{2}{N}},
 }
which means the common coefficient $K(N-1)/4$ in the right-hand side of \eqref{e:GNKN} is optimal. Such extremals exist on the round sphere for $N=n$, see Theorem~\ref{t:CD}(ii), and on the model interval for every $N>1$, see Theorem~\ref{t:model} (after scaling).

 For Riemannian manifolds with a positive lower Ricci bound we obtain the following corollary.

\begin{corollary}\label{c:ricci}
Let $(M^n,g)$ ($n\ge2$) be a connected closed manifold with $\Ric\ge(n-1)g$, and let $\kappa,r,q$ be given by \eqref{e:aqr} with $N=n$. Then for every $u\in H^1(M)$ we have
\eq{
    \Big(\int_M\abs{\nabla u}^2+\kappa^2\int_Mu^2\Big)\Big(\int_M\abs{u}^r\Big)^{2/n}
    \ge \kappa^2\abs{M}^{2/n}\int_M\abs{u}^q,
}
where the integrals are taken with respect to the Riemannian volume, and $\abs{M}\le\omega_n$ by Bishop's volume comparison. If equality holds for a nonconstant $u$, then $(M,g)$ is isometric to $\S^n$.
\end{corollary}

 Corollary~\ref{c:ricci} and Theorem~\ref{t:CD}(iii) are compact, positively curved counterparts of the results of \cite{BalKri,Kristaly} and \cite{CMR} for noncompact manifolds with $\Ric\ge0$. 
On the round sphere we may vary $N$ while keeping $K=n-1$ fixed.

\begin{corollary}\label{c:family}
Let $n\ge2$ and $N\ge n$. Then for every $u\in H^1(\S^n)$ we have
\eq{\label{eq:cor1.4}
    \Big(\fint\abs{\nabla u}^2+\frac{(n-1)(N-1)}{4}\fint u^2\Big)
    \Big(\fint\abs{u}^{\frac{2N}{N-1}}\Big)^{\frac2N}
    \ge \frac{(n-1)(N-1)}{4}\fint\abs{u}^{\frac{2(N+1)}{N-1}} .
}
For $N>n$, equality holds only for constants. For $1<N<n$, \eqref{eq:cor1.4} fails.
\end{corollary}

We now sketch the idea of the proof. 
The proof of Theorem~\ref{t:sphere} uses a spherical analogue of Bakry's lift. Given a positive function $f=v^{-\kappa}$ on a base space $X$, define
\eq{
    F_\tau\coloneqq\big(\tau+z(v(x)-\tau)\big)^{-N/2},\qquad \tau>0,
}
on the spherical join $X*\S^1$, where $z=\sin s\in[0,1]$. When $X=\S^n$ and $N=n$, 
the join is $\S^{n+2}$. For the definition of the spherical join, see Section~\ref{s:sphere}. We express both sides of the Sobolev inequality for $F_\tau$ through the integrals
\eq{
    \int(\abs{\nabla f}^2+\kappa^2 f^2), \qquad \int f^r, \qquad \int f^q
}
over the base, see Lemma~\ref{l:lift}. Applying the sharp Sobolev inequality on $\S^{n+2}$ and optimizing in $\tau$, we obtain \eqref{e:GNsphere}.

For a closed weighted manifold, however, the join could be singular. Therefore we first prove the inequality and classify the nonnegative critical points on the one-dimensional model, i.e.\ the interval $[0,\pi]$ with density proportional to $\sin^{N-1}\theta$. The lift is a quarter of $\S^2$ with density proportional to $x_2^{N-1}x_3$. The interior and convex truncations $\{x_2,x_3\ge\varepsilon\}$ satisfy the $\CD(N+1,N+2)$ condition. We then apply the sharp Sobolev inequality of Cavalletti and Mondino \cite{CMgt} on smooth convex sublevel sets of $\psi\coloneqq-\log(x_2^{N-1}x_3)$ and take the limit. The idea is to use symmetrization and the weighted L\'evy--Gromov inequality \cite{Gromov,Bayle,Milman} to extend the result on the model interval to general closed weighted manifolds.

For the rigidity, the problem is that the lift of a critical point does not automatically solve the Yamabe equation on the lift. For $\S^n$, the defect contains the factor $\ell\coloneqq\Delta v+n(v-c)$, where $c=\lambda/\kappa$ and $\lambda$ is the multiplier in \eqref{e:coef}. Criticality gives merely $\fint f^r\ell =0$. We apply Obata's divergence identity (Lemma~\ref{l:obata}, from the proof of \cite[Proposition~6.1]{Obata}) on $\S^{n+2}$ and integrate first in the $z$ direction. The resulting identity, \eqref{e:crit-identity}, implies the rigidity, together with  $\fint f^r\ell =0$.

\medskip

\noindent{\it Organization of the paper.}
In Section~\ref{s:sphere}, we prove Theorem~\ref{t:sphere} via dimension lift, and classify nonnegative critical points. In Section~\ref{s:CD}, we first handle the one-dimensional model and then extend to weighted manifolds. In Section~\ref{s:consequences}, we prove Corollaries~\ref{c:ricci} and~\ref{c:family}, which lead to further consequences, including the logarithmic Sobolev inequality and a dual formulation. Appendix~\ref{s:appB} records the integrals that are used in the classification of critical points.

\section{The round sphere}\label{s:sphere}

Throughout this section we take $n\ge2$ and use the exponents in \eqref{e:aqr} with $N=n$. For $u\in H^1(\S^n)$, for simplicity of notation, we set 
\eq{
    E(u)\coloneqq\fint_{\S^n}\big(\abs{\nabla u}^2+\kappa^2u^2\big),
    \qquad J(u)\coloneqq\fint_{\S^n}\abs{u}^r,
    \qquad H(u)\coloneqq\fint_{\S^n}\abs{u}^q.
}
With this notation, \eqref{e:GNsphere} reads 
\eq{E(u)J(u)^{2/n}\ge\kappa^2H(u),}  or equivalently $Q(u)\ge\kappa^2$ for $u\ne0$, where \eq{Q(u)=  \frac{ \fint_{\S^n}\big(\abs{\nabla u}^2+\kappa^2u^2\big)
   (\fint_{\S^n}\abs{u}^r)^{2/n}}
   {\fint_{\S^n}\abs{u}^q}=
E(u)J(u)^{2/n}/H(u),} the quotient defined in the introduction. The functionals $E$, $J$ and $H$ are continuously differentiable on $H^1(\S^n)$ by the Sobolev embedding theorem, 
since we have $2<r<q<\frac{2n}{n-2}$ for $n\ge3$, and every finite exponent is admissible when $n=2$.

For a Riemannian manifold $(X,g_X)$, the \emph{spherical join} $X*\S^1$ is obtained from $[0,\frac\pi2]\times X\times\S^1$ by collapsing the $X$ factor at $s=0$ and the circle factor at $s=\frac\pi2$. Its metric on the interior is given by 
\eq{
    \rd s^2+\sin^2s\,g_X+\cos^2s\,\rd\vartheta^2.
}
For a metric space $X$, we use the corresponding warped product length metric \cite[\textsection5.1]{Ketterer}. It is well-known that  when $X=\S^n$, the join is the round sphere $\S^{n+2}$.

In the decomposition $\R^{n+3}=\R^{n+1}\times\R^2$, a point $\Xi\in\S^{n+2}$ has coordinates
\eq{\label{e:joincoord}
    \Xi=\big(z\,\xi,\ \sqrt{1-z^2}\,(\cos\vartheta,\sin\vartheta)\big),
    \qquad z\in[0,1],\ \xi\in\S^n,\ \vartheta\in\R/2\pi\mathbb Z.
}
Here $z=\sin s$, and the set $0<z<1$ has full measure. 
One can check that \eq{\label{e:joinmetric}
    g_{\S^{n+2}}=\frac{\rd z^2}{1-z^2}+z^2g_{\S^n}+(1-z^2)\,\rd\vartheta^2 .
}
Its  volume element is $z^n\,\rd z\,\rd V_{\S^n}\rd\vartheta$. Since $\omega_{n+2}=\frac{2\pi}{n+1}\omega_n$, the normalized measure is
\eq{\label{e:joinmeasure}
    (n+1)z^n\,\rd z\,\rd\xi\,\frac{\rd\vartheta}{2\pi},
}
where $\rd\xi$ denotes the normalized measure on $\S^n$. For any  function $F(z,\xi)$ independent of $\vartheta$, by \eqref{e:joinmetric}  we have 
\eq{\label{e:joingrad}
    \abs{\nabla F}^2=(1-z^2)(\partial_zF)^2+z^{-2}\abs{\nabla_\xi F}^2 .
}
The sets $\{z=0\}$ and $\{z=1\}$ are the great circle and the great $n$-sphere, respectively, where the two factors collapse.

In dimension $n+2$, the sharp Sobolev inequality \eqref{e:sob-intro} reads
\eq{\label{e:sob}
    \fint_{\S^{n+2}}\abs{\nabla F}^2+\frac{n(n+2)}4\fint_{\S^{n+2}}F^2
    \ \ge\ \frac{n(n+2)}4\Big(\fint_{\S^{n+2}}\abs{F}^{\frac{2(n+2)}n}\Big)^{\frac n{n+2}},}
    for $F\in H^1(\S^{n+2}),$ 
with equality if and only if 
$F=c(\alpha+\beta\cdot\Xi)^{-n/2}$ with $c\in\R$ and $\alpha>\abs{\beta}$ \cite{Aubin,Talenti,Obata,GidasSpruck}. We use the equality case only for $F$ bounded above and away from zero; there it is Obata's classification of positive solutions of the critical equation \cite{Obata}.

\smallskip 

Given a positive function $f$ on $\S^n$, put $v\coloneqq f^{-1/\kappa}$. Since $\kappa r=n$, $\kappa q=n+1$ and $2\kappa=n-1$, we have
\eq{
    f=v^{-\kappa},\qquad f^r=v^{-n},\qquad f^q=v^{-n-1},\qquad f^2=v^{1-n},
}
$\abs{\nabla f}^2=\kappa^2v^{-n-1}\abs{\nabla v}^2$ and 
\eq{\label{e:fv}
    \abs{\nabla f}^2+\kappa^2f^2=\kappa^2v^{-n-1}\big(\abs{\nabla v}^2+v^2\big).
}

We now lift $f$ to $\S^{n+2}$. Both sides of the Sobolev inequality for the lift can be expressed in terms of $E(f)$, $J(f)$ and $H(f)$.

\begin{lemma}\label{l:lift}
Let $f\ge c>0$ be a Lipschitz function on $\S^n$, and $v\coloneqq f^{-1/\kappa}$. For $\tau>0$, set
\eq{
    D_\tau\coloneqq\tau+z\,(v(\xi)-\tau),\qquad F_\tau\coloneqq D_\tau^{-n/2}, \qquad \tau>0.
}
Then $F_\tau$ is Lipschitz on $\S^{n+2}$, and we have
\begin{align}
\fint_{\S^{n+2}}F_\tau^{\frac{2(n+2)}n}&=\frac 1 \tau {H(f)},\label{e:liftmass}\\
\fint_{\S^{n+2}}\Big(\abs{\nabla F_\tau}^2+\frac{n(n+2)}4F_\tau^2\Big)&=\frac{n^2}{4\kappa^2\tau}\,E(f)+\frac n2\,J(f).\label{e:liftenergy}
\end{align}
\end{lemma}

\begin{proof}
Given $\xi$, since $D_\tau$ is linear in $z$, we have $0<\min(\tau,\min v)\le D_\tau\le\max(\tau,\max v)$, which means $F_\tau$ is bounded above and away from zero. In terms of the first component $Y=z\xi$ of $\Xi$ in \eqref{e:joincoord}, we have for $Y\ne0$
\eq{
    D_\tau(\Xi)=\tau+\abs{Y}\,\big(v(Y/\abs{Y})-\tau\big).
}
The second term extends by zero at $Y=0$. 

For $Y\ne0$, set $w\coloneqq v-\tau$ and $\hat Y\coloneqq Y/\abs{Y}$. If $0<\abs{Y_2}\le\abs{Y_1}$, then
\eq{
    \bigabs{\abs{Y_1}w(\hat Y_1)-\abs{Y_2}w(\hat Y_2)}
    &\le\norm{w}_\infty\bigabs{\abs{Y_1}-\abs{Y_2}}+\abs{Y_2}\Lip(w)\,\abs{\hat Y_1-\hat Y_2}\\
    &\le\big(\norm{w}_\infty+2\Lip(w)\big)\abs{Y_1-Y_2},
}
where $\Lip(w)$ is taken with respect to the chordal distance on $\S^n$, and we used $\abs{Y_2}\abs{\hat Y_1-\hat Y_2}=\bigabs{\abs{Y_2}\hat Y_1-Y_2}\le\bigabs{\abs{Y_2}-\abs{Y_1}}+\abs{Y_1-Y_2}\le2\abs{Y_1-Y_2}$. If $Y_2=0$, the difference is bounded by $\norm{w}_\infty\abs{Y_1}$. Thus $D_\tau$ and $F_\tau$ are Lipschitz on $\S^{n+2}$. It is clear that both are smooth wherever $v$ is smooth and $Y\ne0$.

To prove \eqref{e:liftmass}, we fix $\xi$ and set $k\coloneqq v(\xi)-\tau$. It is clear that $\partial_zD_\tau=k$, $D_\tau-zk=\tau$,  and 
\eq{
    \frac{\rd}{\rd z}\big(z^{n+1}D_\tau^{-n-1}\big)
    =(n+1)z^nD_\tau^{-n-2}\big(D_\tau-zk\big)
    =(n+1)\tau\,z^nD_\tau^{-n-2}.
}
Integrating it  from $z=0$ to $z=1$, we obtain 
\eq{\label{e:I0}
    (n+1)\int_0^1z^nD_\tau^{-n-2}\,\rd z=\frac{v^{-n-1}}\tau=\frac{f^q}\tau .
}
Since $F_\tau^{2(n+2)/n}=D_\tau^{-n-2}$, \eqref{e:liftmass} follows by integrating over $\xi$ with \eqref{e:joinmeasure}.

For \eqref{e:liftenergy}, from \eqref{e:joingrad} it is easy to show
\eq{
    \abs{\nabla F_\tau}^2=\frac{n^2}4D_\tau^{-n-2}\Big((1-z^2)k^2+\abs{\nabla v}^2\Big).
}
A direct computation yields
\eq{\label{e:key}
\frac n2\frac{\rd}{\rd z}\big(z^{n+1}D_\tau^{-n}\big)+\frac{n^2}4(k^2-\tau^2)z^nD_\tau^{-n-2}=  z^n\Big(\frac{n^2}4(1-z^2)k^2D_\tau^{-n-2}+\frac{n(n+2)}4D_\tau^{-n}\Big).
}
Integrating \eqref{e:key} against $(n+1)\,\rd z$ and using \eqref{e:I0} yield
\eq{
    (n+1)\int_0^1z^n\Big(\abs{\nabla F_\tau}^2+\frac{n(n+2)}4F_\tau^2\Big)\,\rd z&=\frac{n(n+1)}2v^{-n}+\frac{n^2}{4\tau}v^{-n-1}\big(k^2-\tau^2+\abs{\nabla v}^2\big)\\
    &=\frac n2v^{-n}+\frac{n^2}{4\tau}v^{-n-1}\big(\abs{\nabla v}^2+v^2\big),
}
where in the last equality we have used $k^2-\tau^2=v^2-2v\tau$. By \eqref{e:fv}, the last expression is
\eq{
    \frac n2f^r+\frac{n^2}{4\kappa^2\tau}\big(\abs{\nabla f}^2+\kappa^2f^2\big).
}
Integrating over $\xi$ and using \eqref{e:joinmeasure}, we prove \eqref{e:liftenergy}.
\end{proof}

Applying the Sobolev inequality to $F_\tau$ we obtain a one-parameter family of inequalities on $\S^n$. 

\begin{proposition}\label{p:principle} 
Let $f$ be Lipschitz on $\S^n$ with $f\ge c>0$. Then
\eq{\label{e:tau-family}
    \frac{n}{\kappa^2\tau}E(f)+2J(f)\ \ge\ (n+2)\Big(\frac{H(f)}\tau\Big)^{\frac n{n+2}}\qquad\text{for every }\tau>0 .
}
In particular,  we have 
\eq{E(f)J(f)^{2/n}\ge\kappa^2H(f). \label{e:a1}} If equality holds, then $F_\tau$ attains equality in \eqref{e:sob} for $\tau=E(f)/(\kappa^2J(f))$.
\end{proposition}

\begin{proof}
Inequality \eqref{e:tau-family} follows from \eqref{e:sob} and Lemma~\ref{l:lift}. Now take
\eq{
    \tau_*\coloneqq \frac{E(f)}{\kappa^2J(f)}.
}
Since $\frac{n}{\kappa^2\tau_*}E(f)+2J(f)=(n+2)J(f)$, \eqref{e:tau-family} gives
\eq{
    J(f)\ge\Big(\frac{\kappa^2H(f)J(f)}{E(f)}\Big)^{\frac n{n+2}}.
}
This is clearly equivalent to \eqref{e:a1}.
 Equality implies equality in \eqref{e:sob} for $F_{\tau_*}$.
\end{proof}

We now prove the spherical GN inequality, Theorem~\ref{t:sphere}(i).

\begin{proof}[Proof of Theorem~\ref{t:sphere}(i)]
Suppose first that $u$ is Lipschitz. Set $f_\varepsilon\coloneqq(u^2+\varepsilon^2)^{1/2}$ with $\varepsilon>0$. Then $f_\varepsilon$ is Lipschitz and $f_\varepsilon\ge\varepsilon$. It follows that
\eq{
\abs{\nabla f_\varepsilon}=f_\varepsilon^{-1}\abs{u\,\nabla u}\le\abs{\nabla u}.}
Proposition~\ref{p:principle} then implies
\eq{
    \Big(\fint\abs{\nabla u}^2+\kappa^2\fint(u^2+\varepsilon^2)\Big)J(f_\varepsilon)^{2/n}
    \ \ge\ E(f_\varepsilon)J(f_\varepsilon)^{2/n}
    \ \ge\ \kappa^2H(f_\varepsilon).
}
By dominated convergence, we see that $J(f_\varepsilon)\to J(u)$ and $H(f_\varepsilon)\to H(u)$ as $\varepsilon\to0$. Hence \eqref{e:GNsphere} holds for Lipschitz functions. The general case follows by density and the continuity of $E$, $J$ and $H$ on $H^1(\S^n)$. The case $n=2$ is also covered, for which the lift lies on $\S^4$.
\end{proof}

Writing \eqref{e:GNsphere} in terms of the unnormalized measure gives \eqref{e:WZ}. We call the functions in Theorem~\ref{t:sphere}(ii) \emph{bubbles}. We first compute the three functionals for a positive bubble.

\begin{lemma}\label{l:bubble}
Let $b\in\R^{n+1}$ and $A>\abs{b}$. Set $v\coloneqq A+b\cdot\xi$, $f\coloneqq v^{-\kappa}$ and $\delta\coloneqq A^2-\abs{b}^2$. Then
\eq{
    J(f)=\delta^{-n/2},
    \qquad H(f)=A\,\delta^{-(n+2)/2},
    \qquad E(f)=\kappa^2A\,J(f).
}
In particular, $E(f)J(f)^{2/n}=\kappa^2H(f)$, and the optimal parameter in Proposition~\ref{p:principle} is $\tau=A$.
\end{lemma}

\begin{proof} This is an elementary computation; we include it to fix notation.
Let $x\coloneqq b\cdot\xi$.  It is clear that  $\Delta x=-nx$ and $\abs{\nabla x}^2=\abs{b}^2-x^2$. And one can also check that $\Delta v=-n(v-A)$, $\abs{\nabla v}^2=\abs{b}^2-(v-A)^2$, and
\eq{
    \divg\big(v^{-n}\nabla v\big)=v^{-n}\Delta v-nv^{-n-1}\abs{\nabla v}^2=-nv^{-n-1}\big(Av-\delta\big).
}
Set $I_j\coloneqq\fint v^{-j}$. Integration gives $AI_n=\delta I_{n+1}$. Since $\partial_A I_n=-nI_{n+1}$, it follows that
\eq{
    \partial_A(I_n\delta^{n/2})=n\delta^{n/2-1}AI_n-n\delta^{n/2}I_{n+1}=0.
}
Thus, we have that $I_n\delta^{n/2}$ is constant in $A>\abs{b}$. Its limit as $A\to\infty$ is one, hence
\eq{\label{e:J-H}
    J(f)=I_n=\delta^{-n/2}, \qquad H(f)=I_{n+1}=A\delta^{-(n+2)/2}.
}
For the energy, \eqref{e:fv} and integration by parts give
\eq{
    \frac{E(f)}{\kappa^2}
    &=\fint v^{-n-1}\big(\abs{\nabla v}^2+v^2\big)
    =\fint\Big(\frac1nv^{-n}\Delta v+v^{1-n}\Big)\\
    &=\fint\big(-(v-A)v^{-n}+v^{1-n}\big)=AJ(f).
}
Together with \eqref{e:J-H}, this proves the equality and the formula for $\tau$.
\end{proof}

We now consider the Euler--Lagrange equation of $Q$
\eq{\label{e:EL}
    -\Delta f+\kappa^2f+\lambda\abs{f}^{r-2}f=\eta\abs{f}^{q-2}f,
}
where
\eq{\label{e:coef}
    \lambda\coloneqq\frac{rE(f)}{nJ(f)},\qquad \eta\coloneqq\frac{qE(f)}{2H(f)}.
}

\begin{lemma}\label{l:reg}
If $0\leq f\in H^1(\S^n)$ is a nonzero critical point of $Q$, then $f>0$ and $f$ is smooth. If a nonzero $u\in H^1(\S^n)$ attains equality in \eqref{e:GNsphere}, then $\abs{u}$ is such a critical point and $u=\pm\abs{u}$.
\end{lemma}

\begin{proof} The proof is standard. We only sketch it.

Since $E,J,H$ are $C^1$ on $H^1(\S^n)$ and $H(f)>0$, criticality means that $f$ is a weak solution of \eqref{e:EL}, with $\lambda,\eta>0$ because $E(f)\ge\kappa^2\fint f^2>0$.  Since \eqref{e:EL}
is subcritical, the maximum principle, the Sobolev embedding theorem 
and regularity theorem imply that a nonnegative critical point $f$ is positive and smooth.

If $u\ne0$ attains equality, then so does $\abs{u}\in H^1$, since $\abs{\nabla\abs{u}}=\abs{\nabla u}$ a.e. Both minimize $Q$, hence $\abs{u}$ is a nonnegative critical point, hence smooth and positive. Then $\chi\coloneqq u/\abs{u}\in H^1$ and $\chi^2=1$, hence $\nabla\chi=0$ a.e., and $\chi\equiv\pm1$ since $\S^n$ is connected.
\end{proof}

\begin{proof}[Proof of Theorem~\ref{t:sphere}(ii)]
By Lemma~\ref{l:bubble} and homogeneity, every nonzero multiple of a bubble attains equality. Conversely, suppose $u\ne0$ attains equality in \eqref{e:GNsphere}. By Lemma~\ref{l:reg}, we may take $f=\abs{u}$, which is smooth and positive. Put
\eq{
    \tau_*\coloneqq\frac{E(f)}{\kappa^2J(f)}.
}
By Lemma~\ref{l:lift} and Proposition~\ref{p:principle}, $F_{\tau_*}$ is Lipschitz, bounded above and away from zero, and attains equality in \eqref{e:sob}. Note that $F_{\tau_*}$ (weakly) solves the Euler--Lagrange equation
\eq{
    -\Delta F+\frac{n(n+2)}4F=aF^{\frac{n+4}n}
}
for some $a>0$. Since it is bounded above and away from zero, the standard elliptic regularity ensures that it is smooth, and Obata's theorem implies (see \cite{Obata, Obata1962}) 
\eq{
    D_{\tau_*}=F_{\tau_*}^{-2/n}=\alpha+\beta\cdot \Xi
    \qquad\text{for some }\alpha>\abs{\beta}.
}

Write $\beta=(b,\beta')\in\R^{n+1}\times\R^2$. In the coordinates \eqref{e:joincoord}, it becomes
\eq{
    \tau_*+z\big(v(\xi)-\tau_*\big)=\alpha+z\,b\cdot\xi+\sqrt{1-z^2}\,\beta'\cdot(\cos\vartheta,\sin\vartheta).
}
Since the left-hand side is independent of $\vartheta$, we must have $\beta'=0$. Choosing $z=0$ and $z=1$ respectively, we see that $\alpha=\tau_*$ and $v=\tau_*+b\cdot\xi$. Since $v>0$, we have $\tau_*>\abs{b}$. Hence $f=(\tau_*+b\cdot\xi)^{-\kappa}$, as claimed.
\end{proof}

We now consider general positive critical points. We first record the divergence identity.

\begin{lemma}\label{l:obata}
Let $m\ge 3$ and $U\subset\S^m$  be connected  and open, and $W>0$ be a smooth function on $U$. Let
\eq{\label{eq:lem2.5}
    T\coloneqq\nabla^2W-\frac{\Delta W}m\,g,
    \qquad
    \mathcal A\coloneqq W\Delta W-\frac m2\abs{\nabla W}^2+\frac m2W^2.
}
Then we have 
\eq{\label{e:obata}
    \divg\big(W^{1-m}\,T(\nabla W)\big)=W^{1-m}\abs{T}^2+\frac{m-1}m\,W^{-m}\inner{\nabla\mathcal A}{\nabla W}.
}
Moreover, $\mathcal A$ is constant if and only if $F\coloneqq W^{-(m-2)/2}$ solves the Yamabe equation on $U$
\eq{
    -\Delta F+\frac{m(m-2)}4F=aF^{\frac{m+2}{m-2}}
}
for some $a\in\R$.
\end{lemma}

\begin{proof}
The divergence identity \eqref{e:obata} is similar to that in \cite{Obata}. We give the proof. 

Since $T$ is trace-free, $\inner{T}{\nabla^2W}=\abs{T}^2$. The contracted Ricci identity on $\S^m$ yields $\divg\nabla^2W=\nabla\Delta W+(m-1)\nabla W$, and hence
\eq{
    \divg T=\frac{m-1}m\nabla\Delta W+(m-1)\nabla W.
}
Differentiating the definition of $\mathcal A$ gives $\nabla\mathcal A=W\nabla\Delta W-m\,T(\nabla W)+mW\nabla W$, so that
\eq{
    \inner{\divg T}{\nabla W}=\frac{m-1}m\,W^{-1}\inner{\nabla\mathcal A}{\nabla W}+(m-1)W^{-1}T(\nabla W,\nabla W).
}
It follows that
\eq{
    \divg\big(T(\nabla W)\big)
    &=\inner{\divg T}{\nabla W}+\abs{T}^2\\
    &=\abs{T}^2+\frac{m-1}mW^{-1}\inner{\nabla\mathcal A}{\nabla W}+(m-1)W^{-1}T(\nabla W,\nabla W).
}
The product rule applied to $W^{1-m}T(\nabla W)$ now gives \eqref{e:obata}. Finally, differentiating $F=W^{-(m-2)/2}$ yields
\eq{
    -\Delta F+\frac{m(m-2)}4F=\frac{m-2}2\,\mathcal A\,F^{\frac{m+2}{m-2}}. 
}
Hence we complete the proof.
\end{proof}

Using Bochner's formula on $\S^m$
\eq{
    \frac12\Delta\abs{\nabla W}^2-\inner{\nabla W}{\nabla\Delta W}=\abs{\nabla^2W}^2+(m-1)\abs{\nabla W}^2,
}
we have
\eq{\label{e:T-Gamma}
    \abs{T}^2=\Big(\frac12\Delta\abs{\nabla W}^2-\inner{\nabla W}{\nabla\Delta W}\Big)-\frac{(\Delta W)^2}m-(m-1)\abs{\nabla W}^2,
}
which will be used in the next Section. When $U=\S^m$ and $F$ solves the critical equation, $\mathcal A$ is constant, and
\eq{
    \divg\big(W^{1-m}T(\nabla W)\big)=W^{1-m}\abs{T}^2.
}
Integrating over $\S^m$ gives $T\equiv0$. Then $0=\divg T=\frac{m-1}m\nabla(\Delta W+mW)$, so $\Delta W+mW\equiv C$ and $W-\frac Cm$ is a first spherical harmonic or zero. Hence $W=\alpha+\beta\cdot\Xi$, and $W>0$ gives $\alpha>\abs{\beta}$. 

\begin{lemma}\label{l:pressure}
Let $f>0$ be a smooth critical point of $Q$ on $\S^n$, i.e. $f$ is a solution of \eqref{e:EL}, with $\lambda,\eta$ as in \eqref{e:coef}. Set $v\coloneqq f^{-1/\kappa}$ and $c\coloneqq\lambda/\kappa$. Then
\eq{\label{e:pressure}
    v\Delta v=(\kappa+1)\abs{\nabla v}^2-\kappa v^2-cv+\frac\eta\kappa,
}
and
\eq{\label{e:mean}
    \fint_{\S^n}v^{-n}\big(\Delta v+n(v-c)\big)=0.
}
\end{lemma}

\begin{proof}
Since $f=v^{-\kappa}$, we have $f^{r-1}=v^{-\kappa-1}$, $f^{q-1}=v^{-\kappa-2}$ and
\eq{
    \Delta f=-\kappa v^{-\kappa-1}\Delta v+\kappa(\kappa+1)v^{-\kappa-2}\abs{\nabla v}^2.
}
Multiplying \eqref{e:EL} by $v^{\kappa+2}/\kappa$ gives \eqref{e:pressure}. Since
\eq{
    \fint v^{-n}\Delta v=n\fint v^{-n-1}\abs{\nabla v}^2,
}
using \eqref{e:fv} we have
\eq{\label{e:00}
    \fint v^{-n}\big(\Delta v+n(v-c)\big)=n\Big(\frac{E(f)}{\kappa^2}-cJ(f)\Big).
}
By \eqref{e:coef} and $\kappa r=n$, one can check that
\eq{
    c=\frac\lambda\kappa=\frac{rE(f)}{n\kappa J(f)}=\frac{E(f)}{\kappa^2J(f)}.
}
Therefore, the right-hand side of \eqref{e:00} vanishes, which proves \eqref{e:mean}.
\end{proof}

For $s>0$, replacing $f$ by $sf$ preserves criticality and multiplies both $v$ and $c$ by $s^{-1/\kappa}$. Without loss of generality, we normalize $c=1$. For simplicity, we set
\eq{
    h\coloneqq v-1, \qquad \ell\coloneqq \Delta h+nh, \qquad \mathring A\coloneqq \nabla^2h-\frac{\Delta h}{n}g, \qquad \Lambda\coloneqq \frac{\eta}{\kappa}-\frac{n+1}{2}.
}
Then \eqref{e:pressure} and \eqref{e:mean} become
\eq{\label{e:pressure-h}
    \frac{n+1}2\big(\abs{\nabla h}^2+h^2\big)=v\,\ell-\Lambda,
    \qquad \fint_{\S^n}v^{-n}\,\ell=0.
}


\begin{lemma}\label{l:liftW}
Let $0<f\in C^\infty$ be a critical point of $Q$, normalized by $c=1$, and let $h,\ell,\mathring A,\Lambda$ be as above. In the coordinates \eqref{e:joincoord}, we set on $\S^{n+2}$
\eq{
    W\coloneqq1+z\,h(\xi)=(1-z)+z\,v(\xi).
}
Then $W\ge\min\{1,\min v\}>0$, and $W$ is smooth on $\{z>0\}$. Moreover, the lift of $f$ with $\tau=1$ is $F_1\coloneqq W^{-n/2}$. On $\{z>0\}$, we have (with $m=n+2$)
\eq{\label{e:Wformulas}
    \Delta W=\frac\ell z-m\,z\,h,
    \qquad \abs{\nabla W}^2=(1-z^2)h^2+\abs{\nabla h}^2,
    \qquad \abs{T}^2=\frac1{z^2}\Big(\abs{\mathring A}^2+\frac{2\ell^2}{nm}\Big),
}
where $T=\nabla^2W-\frac{\Delta W}m\,g$ as in Lemma~\ref{l:obata}. For $\mathcal A$, we have
\eq{\label{e:Ylift}
    \mathcal A-e_0=\ell\,\Big(\frac1z-1-\frac v{n+1}\Big),
    \qquad \hbox{ with } e_0\coloneqq\frac{(n+2)\,\eta}{(n+1)\,\kappa}.
}
In particular, the lift $F_1$ solves the Yamabe equation on $\S^{n+2}$ if and only if $\ell\equiv0$.
\end{lemma}

\begin{proof}
The positivity and regularity of $W$ follow as in Lemma~\ref{l:lift}. We compute its Hessian on $\{z>0\}$.

Given a smooth function $w$ on $\S^m$, extend it to $\R^{m+1}\setminus\{0\}$ by $\hat w(P)\coloneqq\abs{P}\,w(P/\abs{P})$. It is well-known that for $P\in\S^m$ and $U\in T_P\S^m$,
\eq{\label{e:homhess}
    D^2\hat w(P)(U,U)=\nabla^2w(U,U)+w(P)\,\abs{U}^2 .
}
For $P=(Y,V)\in\R^{n+1}\times\R^2$, the extension of $W$ is
\eq{
    \hat W(P)=\abs{P}+\mathcal H(Y), \qquad \mathcal H(Y)\coloneqq\abs{Y}h(Y/\abs{Y}).
}
Applying \eqref{e:homhess} on $\S^n$, we have
\eq{
    D^2\mathcal H(Y)(U,U)=\frac1{\abs{Y}}\big(\nabla^2h+h\,g_{\S^n}\big)(U^\top,U^\top),
}
where $U^\top$ is the component of $U\in\R^{n+1}$ that is orthogonal to $Y$. For $0<z<1$, we choose an orthonormal basis $(u_1,\ldots,u_n)$ of $T_\xi\S^n$. An orthonormal basis of $T_\Xi\S^{n+2}$ is given by $e_i=(u_i,0)$ for $1\le i\le n$, together with
\eq{
    e_{n+1}=(\sqrt{1-z^2}\,\xi,-z(\cos\vartheta,\sin\vartheta)),\qquad
    e_{n+2}=(0,(-\sin\vartheta,\cos\vartheta)).
}
Note that the $\R^{n+1}$-component of $e_{n+1}$ is parallel to $Y$, and that of $e_{n+2}$ is zero. Applying \eqref{e:homhess} to $W$ on $\S^{n+2}$ yields
\eq{\label{eq:Hessian_W}
    \nabla^2W=D^2\hat W|_{T\S^{n+2}}-Wg=(1-W)\,g+\frac{1}{z}\,B=-zh\,g+\frac{1}{z}B,
}
where the symmetric tensor $B$ is defined by
\eq{
    B(e_i,e_j)\coloneqq(\nabla^2h+hg_{\S^n})(u_i,u_j), \quad\text{for}\quad i,j\leq n, \qquad B(e_{n+1},\cdot)=B(e_{n+2},\cdot)=0.
}
Taking trace of \eqref{eq:Hessian_W} yields 
\eq{
    \Delta W=-mzh+\frac{\ell}{z}, \qquad T=\frac{1}{z}\Big(B-\frac{\ell}{m}g\Big).
}
On ${\rm span}\{e_1,\cdots,e_n\}$, the trace-free part of $B$ coincides with $\mathring A$, hence
\eq{
    \abs{B}^2=\abs{\mathring A}^2+\frac{\ell^2}{n},
}
and then
\eq{
    \abs{T}^2=\frac1{z^2}\Big(\abs{B}^2-\frac{\ell^2}m\Big)=\frac1{z^2}\Big(\abs{\mathring A}^2+\Big(\frac1n-\frac1m\Big)\ell^2\Big)=\frac1{z^2}\Big(\abs{\mathring A}^2+\frac{2\ell^2}{nm}\Big).
}
The gradient formula follows from \eqref{e:joingrad} with $\partial_zW=h$ and $\nabla_\xi W=z\nabla h$. Moreover, all identities in \eqref{e:Wformulas} extend to $z=1$ by continuity.

Finally, combining \eqref{eq:lem2.5}, \eqref{e:pressure-h} and \eqref{e:Wformulas}, we see that the terms in $zh$ and $z^2h^2$ are canceled, and
\eq{
    \mathcal A=\frac\ell z+h\ell-\frac{m}{n+1}v\ell+\frac{m\Lambda}{n+1}+\frac m2 .
}
Since $h=v-1$ and $m=n+2$, we have
\eq{
    h\ell-\frac{m}{n+1}v\ell=-\ell\Big(1+\frac v{n+1}\Big),\qquad
    \frac{m\Lambda}{n+1}+\frac m2=\frac{m(2\Lambda+n+1)}{2(n+1)}=e_0,
}
which proves \eqref{e:Ylift}. The dependence on $z$ shows that $\mathcal A$ is constant only if $\ell\equiv0$. Conversely, if $\ell=0$, then $\Delta h+nh=0$, and hence  $h$ is a first spherical harmonic or zero. Thus $1+zh$ is smooth on all of $\S^{n+2}$, and   the critical equation for $F_1$ follows from Lemma~\ref{l:obata}. Hence we complete the proof.
\end{proof}

It remains to show that $\ell\equiv0$.

\begin{proof}[Proof of Theorem~\ref{t:sphere}(iii)]
By Lemma~\ref{l:reg}, $f$ is smooth and positive. Normalize $c=1$ and  let $W$ be as in Lemma~\ref{l:liftW}, and set $m=n+2$.

Fix $0<\varepsilon<1$ and let $\Omega_\varepsilon\coloneqq\{z\ge\varepsilon\}\subset\S^{n+2}$. The function $W$ is smooth in a neighborhood of $\Omega_\varepsilon$. Integrate \eqref{e:obata} over $\Omega_\varepsilon$. In the last term replace $\nabla\mathcal A$ by $\nabla(\mathcal A-e_0)$ and integrate by parts, using
\eq{
    \divg\big(W^{-m}\nabla W\big)=W^{-m-1}\big(W\Delta W-m\abs{\nabla W}^2\big).
}
We obtain
\eq{\label{e:obata-eps}
    \int_{\Omega_\varepsilon}W^{1-m}\abs{T}^2-\frac{m-1}m\int_{\Omega_\varepsilon}(\mathcal A-e_0)W^{-m-1}\big(W\Delta W-m\abs{\nabla W}^2\big)=\int_{\{z=\varepsilon\}}\inner{Z_\varepsilon}{\nu},
}
where $\nu$ is the outer unit normal of $\Omega_\varepsilon$ and $Z_\varepsilon\coloneqq W^{1-m}T(\nabla W)-\frac{m-1}m(\mathcal A-e_0)W^{-m}\nabla W$.
Since the functions $h$, $\ell$ and $\mathring A$ are bounded on $\S^n$, and $W$ is bounded above and away from zero, by \eqref{e:Wformulas} and \eqref{e:Ylift}, we have $\abs{T}\le C/z$, $\abs{\nabla W}\le C$ and $\abs{\mathcal A-e_0}\le C/z$. Thus $\abs{Z_\varepsilon}\le C/\varepsilon$ on $\{z=\varepsilon\}$. 
It is easy to see that the area of $\{z=\varepsilon\}$ is $O(\varepsilon^n)$, and hence the boundary integral tends to zero at rate $O(\varepsilon^{n-1})$. The two integrands on the left of \eqref{e:obata-eps} are $O(z^{-2})$. They are integrable by \eqref{e:joinmeasure} since $n\ge2$. Dominated convergence now gives
\eq{\label{e:obata-int}
    \fint_{\S^{n+2}}W^{1-m}\abs{T}^2=\frac{m-1}m\fint_{\S^{n+2}}(\mathcal A-e_0)W^{-m-1}\big(W\Delta W-m\abs{\nabla W}^2\big).
}

We now use a simple fact that both integrands are independent of $\vartheta$. For each $\xi$, we integrate in $z$ against $(n+1)z^n\,\rd z$, using \eqref{e:Wformulas}, \eqref{e:Ylift} and \eqref{e:pressure-h}. The one-dimensional integrals are evaluated in Appendix~\ref{s:appB} with $N=n$. Setting
\eq{\label{e:AB}
    A_n(v)\coloneqq\frac{(n+1)(v+n-1)}{n(n-1)\,v^n},\qquad B_n(v)\coloneqq\frac{(n-1)v+n+1}{n^2(n+1)\,v^n},
}
we find that the left-hand side of \eqref{e:obata-int} is
\eq{
    \fint_{\S^n}A_n(v)\big(\abs{\mathring A}^2+\frac{2\ell^2}{n(n+2)}\big),
}
while the right-hand side is
\eq{
    \fint_{\S^n}\big[\big(\frac{2A_n(v)}{n(n+2)}-B_n(v)\big)\ell^2+\frac{2\Lambda}{n(n+1)}v^{-n}\ell\big].
}
Therefore, we have
\eq{\label{e:crit-identity}
    \fint_{\S^n}\Big(A_n(v)\,\abs{\mathring A}^2+B_n(v)\,\ell^2\Big)=\frac{2\Lambda}{n(n+1)}\fint_{\S^n}v^{-n}\,\ell .
}
By \eqref{e:pressure-h}, the right-hand side vanishes. Since $v>0$, both coefficients $A_n(v)$ and $B_n(v)$ are positive. Hence $\mathring A\equiv0$ and $\Delta h+nh=\ell\equiv0$. It follows that $h=b\cdot\xi$ for some $b\in\R^{n+1}$. Positivity of $v=1+b\cdot\xi$ gives $\abs{b}<1$. Restoring the normalization gives $f=C(A+b\cdot\xi)^{-\kappa}$, which is a minimizer by Lemma~\ref{l:bubble} and homogeneity.
\end{proof}

\section{Smooth weighted manifolds}\label{s:CD}

Let $(M^n,g,\mu)$ be a closed connected weighted manifold of dimension $n\ge2$ as in Theorem~\ref{t:CD}. 
Fix $N\ge n$ and take $\kappa,r,q$ as in \eqref{e:aqr}. For $u\in H^1(M)$, set as above
\eq{
    E(u)\coloneqq \int_M\big(\abs{\nabla u}^2+\kappa^2u^2\big)\dmu,
    \qquad J(u)\coloneqq \int_M\abs{u}^r\dmu,
    \qquad H(u)\coloneqq \int_M\abs{u}^q\dmu.
}
One sees that 
these functionals are continuous on $H^1(M)$ by the Sobolev embedding as in the previous section. For the one-dimensional model we use the same notation with respect to the probability measure $\nu_N$. The following lemma is elementary, and we omit the proof.

\begin{lemma}\label{l:scaling}
Suppose that $(M,g,\mu)$ satisfies $\CD(K,N)$ with $K>0$. Then $(M,\tilde g,\mu)$ satisfies $\CD(N-1,N)$ for $\tilde g\coloneqq\frac K{N-1}g$. Inequality \eqref{e:GNKN} for $g$ is equivalent to \eqref{e:GNKN} for $\tilde g$ with $K=N-1$.
\end{lemma}

By Lemma~\ref{l:scaling}, we may assume $K=N-1$.

We first prove the inequality on the model interval. For any real number $N>1$, equip $[0,\pi]$ with the probability measure
\eq{
    \nu_N\coloneqq c_N\sin^{N-1}\theta\,\rd\theta\quad\text{on }[0,\pi].
} 
 The corresponding Laplacian is  given by
\eq{   
    L_Nf :=  f''+(N-1)\cot \theta\, f'.
}
Moreover, it is easy to check that  the density 
$e^{-\psi}=\sin^{N-1}\theta$ satisfies
\eq{
    \psi''-\frac{\psi'^2}{N-1}=N-1.
} 
Hence, the model is a $\CD(N-1,N)$ space.
For $s\in[0,1]$, define $\theta_s$ by $\nu_N([0,\theta_s])=s$. The isoperimetric profile is given by
\eq{
    I_N(s)=c_N\sin^{N-1}\theta_s,
}
which is symmetric about $1/2$ and vanishes at $0$ and $1$. Clearly it is concave.

Suppose first that $N\ge2$ is an integer. Write a point of $\S^{N+2}\subset\R\times\R^N\times\R^2$ as $(y_1,y',w)$. The lift of a function on the model interval depends only on
\eq{
    y_1=z\cos\theta, \qquad \abs{y'}=z\sin\theta, \qquad \abs{w}=\sqrt{1-z^2},
}
which determine a point on a quarter of $\S^2$.

We now use this quarter sphere to define the lift for every real $N>1$. Set
\eq{
    \mathcal Q\coloneqq\{x\in\S^2:\ x_2\ge0,\ x_3\ge0\},
    \qquad x=\big(z\cos\theta,\ z\sin\theta,\ \sqrt{1-z^2}\big),\qquad z\in[0,1],\ \theta\in[0,\pi],
}
and equip $\mathcal Q$ with the round metric $\frac{\rd z^2}{1-z^2}+z^2\rd\theta^2$ and area element $z(1-z^2)^{-1/2}\rd z\,\rd\theta$. Then the probability measure
\eq{\label{e:muQ}
    \mu_{\mathcal Q}\coloneqq (N+1)c_N\,x_2^{N-1}x_3\,\rd A=(N+1)z^N\rd z\;\rd\nu_N(\theta)
}
has the same form as \eqref{e:joinmeasure}, with $\S^n$ replaced by the model interval. When $N$ is an integer, the map
\eq{
    (y_1,y',w)\mapsto(y_1,\abs{y'},\abs{w})
}
identifies $\S^{N+2}/({\rm O}(N)\times {\rm O}(2))$ with $\mathcal Q$ and takes normalized spherical measure to $\mu_{\mathcal Q}$.

Given a positive function $f$ on $[0,\pi]$, let $v\coloneqq f^{-1/\kappa}$. As in the preceding section, for $\tau>0$ we set
\eq{
    D_\tau\coloneqq\tau+z\,(v(\theta)-\tau),
    \qquad F_\tau\coloneqq D_\tau^{-N/2}\qquad\text{on }\mathcal Q.
}
The identities of Lemma~\ref{l:lift} also hold for this lift.

\begin{lemma}\label{l:liftQ}
Let $N>1$ and let $f$ be Lipschitz on $[0,\pi]$ with $f\ge c>0$. For every $\tau>0$, the function $F_\tau$ is Lipschitz on $\mathcal Q$ and satisfies
\eq{\label{eq:lem3.2}
    \int_{\mathcal Q}F_\tau^{\frac{2(N+2)}N}\rd\mu_{\mathcal Q}&=\frac{H(f)}\tau, \\
    \int_{\mathcal Q}\Big(\abs{\nabla F_\tau}^2+\frac{N(N+2)}4F_\tau^2\Big)\rd\mu_{\mathcal Q}&=\frac{N^2}{4\kappa^2\tau}E(f)+\frac N2J(f),
}
where $E$, $J$ and $H$ are computed with respect to $\nu_N$. If the Sobolev inequality
\eq{\label{e:sobQ}
    \int_{\mathcal Q}\abs{\nabla F_\tau}^2\rd\mu_{\mathcal Q}+\frac{N(N+2)}4\int_{\mathcal Q}F_\tau^2\rd\mu_{\mathcal Q}\ \ge\ \frac{N(N+2)}4\Big(\int_{\mathcal Q}\abs{F_\tau}^{\frac{2(N+2)}N}\rd\mu_{\mathcal Q}\Big)^{\frac N{N+2}}
}
holds for every $\tau>0$, then
\eq{\label{ineq:lem3.2}
    E(f)J(f)^{2/N}\ge\kappa^2H(f).
}
\end{lemma}

\begin{proof}
In the coordinates $(z,\theta)$, we have
\eq{
    \abs{\nabla F}^2=(1-z^2)(\partial_zF)^2+z^{-2}(\partial_\theta F)^2.
}
Note that
\eq{
    f^r=v^{-N}, \qquad f^q=v^{-N-1}, \qquad f'^2+\kappa^2f^2=\kappa^2v^{-N-1}(v'^2+v^2).
}
Using the same computation as in Lemma~\ref{l:lift} (with $\nabla_\xi$ replaced by $\partial_\theta$), the desired \eqref{eq:lem3.2} follows from \eqref{e:muQ}. Finally, \eqref{ineq:lem3.2} follows by taking $\tau=E(f)/(\kappa^2J(f))$ as in Proposition~\ref{p:principle}.

To see that $F_\tau$ is Lipschitz also at $z=0$, we note that $z(v(\theta)-\tau)$ is the homogeneous extension of degree one of a Lipschitz function on the upper unit semicircle. Using the same estimate as in the proof of Lemma~\ref{l:lift}, we see that this extension is Lipschitz on the closed upper half-plane. Composing with the projection $x\mapsto(x_1,x_2)$ gives the Lipschitz bound for $D_\tau$ on $\mathcal Q$. Since $D_\tau\ge\min\{\tau,\min v\}>0$, we obtain the bound for $F_\tau$. Hence we complete the proof.
\end{proof}

We next compute the weighted Ricci tensor of $\mathcal Q$.

\begin{lemma}\label{l:CDQ}
Set $\psi\coloneqq-\log(x_2^{N-1}x_3)$, then
\eq{
    \Ric+\nabla^2\psi-\frac1N\,\rd\psi\otimes\rd\psi
    =(N+1)\,g+\frac{N-1}N\big(\rd\log x_2-\rd\log x_3\big)^{\otimes2}
    \ \ge\ (N+1)\,g.
}
In particular, the Bakry--\'Emery condition $\CD(N+1,N+2)$ holds in the interior of $\mathcal Q$.
\end{lemma}

\begin{proof}
On $\S^2$ we have $\Ric=g$ and $\nabla^2x_i=-x_ig$. Writing $\ell_i\coloneqq\rd\log x_i$, we obtain $\nabla^2(-\log x_i)=g+\ell_i^{\otimes2}$. Since $(N+2)-\dim\mathcal Q=N$, it follows that
\eq{
    \Ric_{\psi,N+2}&=\Ric+\nabla^2\psi-\frac{\rd\psi\otimes\rd\psi}N\\
    &=(N+1)g+(N-1)\ell_2^{\otimes2}+\ell_3^{\otimes2}-\frac1N\big((N-1)\ell_2+\ell_3\big)^{\otimes2}\\
    &=(N+1)g+\frac{N-1}N(\ell_2-\ell_3)^{\otimes2},
}
which completes the proof.
\end{proof}

For the Sobolev inequality on $\mathcal Q$ we use the following theorem of Cavalletti and Mondino \cite{CMgt}. Here $\CD^*(K,N')$ denotes the reduced curvature--dimension condition (see \cite{BacherSturm10}) and $\abs{\nabla F}$ denotes the slope of $F$. For Lipschitz functions on the spaces considered below, the slope agrees almost everywhere with the length of the gradient in the smooth case and with the minimal weak upper gradient in the metric case \cite{Cheeger}. For these notions we refer to \cite{Sturm,LottVillani,BacherSturm10} and \cite[\textsection2]{MS}.

\begin{theorem}[cf.\ \cite{CMgt}]\label{t:CM}
Let $(X,d,m)$ be an essentially non-branching $\CD^*(K,N')$ space with $m(X)=1$, $K>0$ and $2<N'<\infty$. Set $p\coloneqq\frac{2N'}{N'-2}$. Then every Lipschitz function $F$ on $X$ satisfies
\eq{
    \frac{KN'}{(p-2)(N'-1)}
    \Big(\norm{F}_{L^p(m)}^2-\norm{F}_{L^2(m)}^2\Big)
    \le\ \int_X\abs{\nabla F}^2\rd m.
}
\end{theorem}

We now apply Theorem~\ref{t:CM} to prove the Sobolev inequality on $\mathcal Q$.

\begin{proposition}\label{p:sobQ}
Let $N>1$. Then every Lipschitz function $F$ on $\mathcal Q$ satisfies \eqref{e:sobQ}.
\end{proposition}

\begin{proof}
Let $\psi\coloneqq-\log(x_2^{N-1}x_3)$. Since $\Ric=g$ on $\S^2$ and $\Ric_{\psi,N+2}\ge(N+1)g$, we have
\eq{
    \nabla^2\psi\ge Ng+\frac1N\,\rd\psi\otimes\rd\psi\ge Ng,
}
which means $\psi$ is strictly convex in the interior $\mathcal Q^\circ$. For each regular value $R>\min\psi$, set
\eq{
    \mathcal Q_R\coloneqq\{x\in\mathcal Q^\circ:\psi(x)\le R\}.
}
Since $\psi\to\infty$ at $\partial\mathcal Q$, the sets $\mathcal Q_R$ are compact and exhaust $\mathcal Q^\circ$. Note that $\partial \mathcal Q_R$ is smooth and strictly convex, since the second fundamental form with respect to the outer unit normal is the restriction of $\nabla^2\psi/\abs{\nabla\psi}$ to $\partial\mathcal Q_R$.

Equip $\mathcal Q_R$ with Riemannian distance and the normalized measure
\eq{
    \mu_R\coloneqq\frac{\mu_{\mathcal Q}|_{\mathcal Q_R}}{\mu_{\mathcal Q}(\mathcal Q_R)}.
}
By Lemma~\ref{l:CDQ} and the characterization of the CD condition on weighted manifolds with convex boundary \cite[Thm.~7.8]{GKMS}, $(\mathcal Q_R,\mu_R)$ satisfies $\CD(N+1,N+2)$. In particular, it is essentially non-branching. Applying Theorem~\ref{t:CM} with $K=N+1$ and $N'=N+2$, we obtain
\eq{
    \frac{N(N+2)}4\left[\left(\int_{\mathcal Q_R}\abs{F}^{\frac{2(N+2)}N}\,\rd\mu_R\right)^{\frac N{N+2}}-\int_{\mathcal Q_R}F^2\,\rd\mu_R\right]
    \le \int_{\mathcal Q_R}\abs{\nabla F}^2\,\rd\mu_R
}
for every Lipschitz function $F$ on $\mathcal Q$. Since $\mu_{\mathcal Q}(\partial\mathcal Q)=0$, we have $\mu_{\mathcal Q}(\mathcal Q_R)\to1$. Letting $R\to\infty$ through regular values gives \eqref{e:sobQ} by dominated convergence.
\end{proof}

\begin{remark}
Stereographic projection from $e_1$ maps $\mathcal Q\setminus\{e_1\}$ onto the closed quadrant $\{y_2,y_3\ge0\}\subset\R^2$, with $x_i=2y_i/(1+\abs{y}^2)$ for $i=2,3$. Under this projection, Proposition~\ref{p:sobQ} gives the sharp Sobolev inequality on the quadrant with weight $y_2^{N-1}y_3$ and effective dimension $N+2$. Cabr\'e and Ros-Oton \cite[Thm.~1.3]{CabreRosOton} proved this inequality, and Nguyen \cite[Prop.~4.1]{Nguyen15} characterized its equality cases. Lemma~\ref{l:CDQ} is the analogue for two weight factors of the curvature bound $\CD(n+b-1,n+b)$ on the hemisphere $\{x_{n+1}>0\}\subset\S^n$ with density $x_{n+1}^b$ \cite[pp.~322--323]{BGL}.
\end{remark}

We can now prove the Gagliardo--Nirenberg inequality on the model interval.

\begin{theorem}\label{t:model}
Let $N>1$. Every Lipschitz function $f$ on $[0,\pi]$ satisfies
\eq{\label{e:GNmodel}
    \Big(\int_0^\pi\big(f'^2+\kappa^2f^2\big)\rd\nu_N\Big)\Big(\int_0^\pi\abs{f}^r\rd\nu_N\Big)^{2/N}\ \ge\ \kappa^2\int_0^\pi\abs{f}^q\rd\nu_N,
}
with equality for $f=(A+B\cos\theta)^{-\kappa}$, $A>\abs{B}$.
\end{theorem}

\begin{proof}
If $f\ge c>0$, then the inequality follows directly  from Lemma~\ref{l:liftQ}
and Proposition~\ref{p:sobQ}. For a general Lipschitz function $f$, we apply the inequality to $f_\varepsilon\coloneqq(f^2+\varepsilon^2)^{1/2}$ and let $\varepsilon\to0$, as in the proof of Theorem~\ref{t:sphere}(i).

Let  $v\coloneqq A+B\cos\theta$. One can check easily that  $L_Nv=-N(v-A)$ and $v'^2=B^2-(v-A)^2$. Then the computation in Lemma~\ref{l:bubble} with $N$ in place of $n$ therefore yields equality for $f=v^{-\kappa}$.
\end{proof}

Let $H^1(\nu_N)$ be the completion of the Lipschitz functions on $[0,\pi]$ in the norm
\eq{
    \Big(\int_0^\pi(f'^2+f^2)\,\rd\nu_N\Big)^{1/2}.
}

\begin{lemma}\label{l:modelembed}
For every $N>1$ there is a $p>q$ such that $H^1(\nu_N)$ embeds continuously into $L^p(\nu_N)$. In particular, \eqref{e:GNmodel} holds for every $f\in H^1(\nu_N)$, and $E$, $J$ and $H$ are continuously differentiable on $H^1(\nu_N)$.
\end{lemma}

\begin{proof}
The model interval is non-branching and satisfies $\CD(N-1,N)$, hence also $\CD(N-1,N')$ for $N'\ge N$. Choose $\max\{N,2\}<N'<N+1$ and set $p\coloneqq\frac{2N'}{N'-2}$. Then $p>q$, and Theorem~\ref{t:CM} gives the required bound for Lipschitz functions. The embedding follows by density.
\end{proof}

We pass from the model interval to $M$ by symmetrization. For an open set $\Omega\subset M$ with smooth boundary, let
\eq{
    P_\mu(\Omega)\coloneqq\frac{\int_{\partial\Omega}e^{-\varphi}\rd A}{\int_M e^{-\varphi}\rd V_g}
}
denote its weighted perimeter.

The weighted L\'evy--Gromov inequality implies the following comparison with the model profile $I_N$. For $N=n$ this is Gromov's theorem \cite{Gromov}. For $N\ge n$, see \cite[Thm.~3.4.18]{Bayle}, \cite[Cor.~1.4]{Milman} and \cite{Morgan}.

\begin{theorem}[cf.\ \cite{Gromov,Bayle,Milman,Morgan}]\label{t:LG}
Let $(M^n,g,\mu)$ be a closed connected weighted $\CD(N-1,N)$ manifold with $N\ge n$. Then every open set $\Omega\subset M$ with smooth boundary satisfies $P_\mu(\Omega)\ge I_N(\mu(\Omega))$.
\end{theorem}

For a nonnegative Borel function $u$ on $M$, denote by $u^*$ the nonincreasing rearrangement on $[0,\pi]$, $u^*(\theta)\coloneqq\inf\{t\ge0:\mu(\{u>t\})\le\nu_N([0,\theta])\}$, so that
\eq{
    \nu_N(\{u^*>t\})=\mu(\{u>t\})\qquad\text{for every }t.
}
Hence
\eq{
    \int F(u^*)\rd\nu_N=\int F(u)\dmu
}
for every nonnegative Borel function $F$. If $u\le w+\delta$, then $\{u>t\}\subset\{w>t-\delta\}$ and hence $u^*\le w^*+\delta$. Interchanging $u$ and $w$, we have
\eq{
    \sup\abs{u^*-w^*}\le\sup\abs{u-w}.
}
Symmetrization also commutes with truncation. In particular, for $t\ge0$,
\eq{
    (\min(u,t))^*=\min(u^*,t), \qquad ((u-t)_+)^*=(u^*-t)_+.
}

The L\'evy--Gromov inequality and the coarea formula imply the following P\'olya--Szeg\H{o} inequality.

\begin{lemma}\label{l:PS}
Let $(M^n,g,\mu)$ be a closed connected weighted manifold satisfying $\CD(N-1,N)$ with $N\ge n$. If $u\ge0$ is Lipschitz on $M$, then $u^*$ is Lipschitz on $[0,\pi]$, and
\eq{\label{eq:lem3.10}
    \int_0^\pi\abs{u^{*\prime}}^2\rd\nu_N\le\int_M\abs{\nabla u}^2\dmu.
}
\end{lemma}

\begin{proof}
We first assume that $u>0$ is a Morse function. Then the distribution $m(t)\coloneqq\mu(\{u>t\})$ is continuous and strictly decreasing on $[\min u,\max u]$, hence $u^*$ is also continuous and strictly decreasing. At a regular value $t$, set
\eq{
    \rd\mu_{n-1}\coloneqq \frac{e^{-\varphi}\rd A}{\int_Me^{-\varphi}\rd V_g} \qquad \text{on}\quad \{u=t\}.
}
The coarea formula implies
\eq{
    -m'(t)=\int_{\{u=t\}}\abs{\nabla u}^{-1}\rd\mu_{n-1}.
}
Using Cauchy--Schwarz and Theorem~\ref{t:LG}, we have
\eq{
    \int_{\{u=t\}}\abs{\nabla u}\,\rd\mu_{n-1}\ge\frac{P_\mu(\{u>t\})^2}{-m'(t)}\ge\frac{I_N(m(t))^2}{-m'(t)}.
}

On the model interval, differentiating $\nu_N([0,\theta])=m(u^*(\theta))$ at regular value $t=u^*(\theta)$ yields
\eq{
    \abs{u^{*\prime}(\theta)}=\frac{I_N(m(t))}{-m'(t)}.
}
Using the coarea formula, we deduce \eqref{eq:lem3.10}. Moreover, since
\eq{
    -m'(t)\ge \frac{I_N(m(t))}{\max\abs{\nabla u}},
}
we have $\abs{u^{*\prime}}\le\max\abs{\nabla u}$ between successive critical values. Since there are only finitely many critical values and $u^*$ is continuous, the same bound holds for $\Lip(u^*)$.

For a general Lipschitz function $u\ge0$, we choose positive Morse functions $u_k$ converging uniformly to $u$, with $\nabla u_k\to\nabla u$ in $L^2(\mu)$ and $\sup_k\Lip(u_k)<\infty$. By contraction, we also have $u_k^*\to u^*$ uniformly. Therefore, the uniform Lipschitz bound passes to $u^*$, and lower semicontinuity of the Dirichlet energy yields \eqref{eq:lem3.10}.
\end{proof}

\begin{proof}[Proof of Theorem~\ref{t:CD}(i)]
By Lemma~\ref{l:scaling} we may take $K=N-1$. Since $\abs{\nabla\abs{u}}=\abs{\nabla u}$ a.e. and $E$, $J$ and $H$ are continuous on $H^1(M)$, we may assume that $u$ is nonnegative and Lipschitz. Symmetrization preserves the $L^2$, $L^r$ and $L^q$ norms and decreases the Dirichlet energy according to Lemma~\ref{l:PS}. Applying Theorem~\ref{t:model} to $u^*$ yields
\eq{
    E(u)J(u)^{2/N}\ \ge\ E(u^*)J(u^*)^{2/N}\ \ge\ \kappa^2H(u^*)=\kappa^2H(u),
}
which proves \eqref{e:GNKN}.
\end{proof}

For a constant $C$ we have
\eq{
    E(C)J(C)^{2/N}=\kappa^2\abs{C}^{2+2r/N}=\kappa^2\abs{C}^q=\kappa^2H(C).
}
Hence the infimum of $EJ^{2/N}/H$ on every $\CD(N-1,N)$ manifold is $\kappa^2$.

\begin{proof}[Proof of Theorem~\ref{t:CD}(ii)]
Take $K=N-1$ by Lemma~\ref{l:scaling}. Note that equality is attained by constant functions. Moreover, for $N=n$, the spherical extremals in Theorem~\ref{t:sphere}(ii) attain equality on the unit sphere.

Conversely, if $u\ne0$ attains equality, then so is $\abs{u}$. Hence $\abs{u}$ is a nonnegative critical point. By regularity, $\abs{u}$ is smooth and strictly positive and $u$ has a fixed sign. If $u$ is nonconstant, part~(iii) (proved below) yields $N=n$ and provides an isometry of $(M,g)$ with the unit sphere under which $\abs{u}=C(A+b\cdot\xi)^{-\kappa}$ with $A>\abs{b}>0$. Rescaling the metric proves the claim for general $K>0$.
\end{proof}

We now prove Theorem~\ref{t:CD}(iii) together with the following classification on the model interval.

\begin{theorem}\label{t:modelcrit}
Let $N>1$, and compute $E$, $J$ and $H$ with respect to $\nu_N$. If $0\not\equiv f\in H^1(\nu_N)$ is a nonnegative critical point of $EJ^{2/N}/H$, then $f=C(A+B\cos\theta)^{-\kappa}$ for some $C>0$ and $A>\abs{B}$.
\end{theorem}

By Lemma~\ref{l:modelembed}, we know that the quotient is differentiable at $f$ on $H^1(\nu_N)$. For $1<N<2$, we need to test functions that reach the endpoints in order to recover the natural boundary conditions.

As in the proof of Theorem~\ref{t:sphere}(iii), we use the divergence identity \eqref{e:obata}. Let 
\eq{
    \Gamma(u,w)\coloneqq\inner{\nabla u}{\nabla w},\qquad \Gamma(u)\coloneqq\abs{\nabla u}^2,\qquad \Gamma_2(u)\coloneqq\frac12L\Gamma(u)-\Gamma(u,Lu).
}
 Integration by parts, we have  
\eq{
    \int\Gamma(u,w)\dmu=-\int uLw\dmu.
}
Using Bochner's formula we have
\eq{
    \Gamma_2(u)=\abs{\nabla^2u}^2+(\Ric+\nabla^2\varphi)(\nabla u,\nabla u).
}

The following decomposition can be viewed as the weighted version of \eqref{e:T-Gamma}.

\begin{lemma}\label{l:Bochner}
Let $(M^n,g,\mu)$ be a $\CD(N-1,N)$ space with $N\ge n$. For a smooth function $u$, set
\eq{
    \mathcal C(u)\coloneqq \Gamma_2(u)-\frac{(Lu)^2}N-(N-1)\Gamma(u).
}
If $N>n$, then
\eq{\label{e:C}
    \mathcal C(u)=\abs{\nabla^2u-\frac{\Delta u}n\,g}^2+\frac{\big((N-n)\Delta u+n\inner{\nabla\varphi}{\nabla u}\big)^2}{nN(N-n)}+\big(\Ric_{\varphi,N}-(N-1)g\big)(\nabla u,\nabla u).
}
If $N=n$, then the middle term in \eqref{e:C} is omitted. In both cases $\mathcal C(u)\ge0$. 

On the model interval only the middle term in \eqref{e:C} remains, and
\eq{\label{eq2:lem3.12}
    \mathcal C(u)=\frac{N-1}N\big(u''-u'\cot\theta\big)^2.
}
\end{lemma}

\begin{proof}
For $N>n$, note that
\eq{
    \abs{\nabla^2u}^2=\abs{\nabla^2u-\frac{\Delta u}ng}^2+\frac{(\Delta u)^2}n
}
and
\eq{
    \Ric+\nabla^2\varphi=\Ric_{\varphi,N}+\frac{\rd\varphi\otimes\rd\varphi}{N-n}.}
Since $Lu=\Delta u-\inner{\nabla\varphi}{\nabla u}$, it is clear that \eqref{e:C} follows from the identity
\eq{
    \frac{x^2}n+\frac{y^2}{N-n}-\frac{(x-y)^2}N=\frac{(((N-n)x+ny)^2}{nN(N-n)}
}
with $x=\Delta u$ and 
$y=\inner{\nabla\varphi}{\nabla u}$. For $N=n$ the weight is constant, and the claim follows easily from the trace decomposition of the Hessian. Finally, for the model interval, substitution of
\eq{
    \Gamma_2(u)=u''^2+\frac{N-1}{\sin^2\theta}u'^2
}
proves \eqref{eq2:lem3.12}.
\end{proof}

Next, we show the weighted form of Lemma~\ref{l:obata}.

\begin{lemma}\label{l:obataG}
Let $(Z,g_Z,\mu_Z)$ be a smooth weighted manifold with weighted Laplacian $L$. For $D>1$ and a smooth positive function $W$ on $Z$, set
\eq{
    V\coloneqq\frac12\nabla\Gamma(W)-\frac{LW}D\nabla W,\qquad \mathcal A\coloneqq W\,LW-\frac D2\Gamma(W)+\frac D2W^2.
}
Then
\eq{\label{e:obataG}
    \divg_\mu\big(W^{1-D}V\big)=W^{1-D}\Big[\Gamma_2(W)-\frac{(LW)^2}D-(D-1)\Gamma(W)\Big]+\frac{D-1}D\,W^{-D}\,\Gamma(\mathcal A,W),}
where $\divg_\mu$ is the weighted divergence (namely $Lu=\divg_\mu\nabla u$).
\end{lemma}

\begin{proof}
From the definition of $\Gamma_2$, we have
\eq{
    \divg_\mu V=\frac12L\Gamma(W)-\frac1D\big(\Gamma(LW,W)+(LW)^2\big)=\Gamma_2(W)-\frac{(LW)^2}D+\frac{D-1}D\Gamma(W,LW).
}
Noting that
\eq{
    \nabla\mathcal A=W\nabla LW-DV+DW\nabla W,
}
we have 
\eq{
    W\Gamma(LW,W)=\Gamma(\mathcal A,W)+D\inner{V}
    {\nabla W}-DW\Gamma(W).
}
Combining it with
\eq{
    \divg_\mu(W^{1-D}V)=W^{1-D}\divg_\mu V-(D-1)W^{-D}\inner{V}{\nabla W},
}
we obtain \eqref{e:obataG}.
\end{proof}

\begin{remark}
In particular, on $\S^m$ with $D=m$, we have $V=T(\nabla W)$. In view of \eqref{e:T-Gamma}, the bracket in \eqref{e:obataG} is exactly $\abs{T}^2$. Hence we recover Lemma~\ref{l:obata}.
\end{remark}

Let $(X,g_X,\mu_X)$ be either $(M,g,\mu)$ or the model interval $((0,\pi),\rd\theta^2,\nu_N)$. Denote by $L_X$, $\Gamma^X$ and $\Gamma_2^X$ the associated weighted operators. On the half-join $Z\coloneqq(0,\frac\pi2)\times X$, set
\eq{
    g_Z\coloneqq\rd s^2+\sin^2s\,g_X, \qquad
    \rd\mu_Z\coloneqq(N+1)\sin^Ns\cos s\,\rd s\,\rd\mu_X.
}
Writing $z=\sin s$, we have $\rd\mu_Z=(N+1)z^N\rd z\,\rd\mu_X$. On $Z$ we have
\eq{\label{e:LZ}
    L=\partial_s^2+b\,\partial_s+\sigma L_X, \qquad
    \Gamma(F,G)=F_sG_s+\sigma\,\Gamma^X(F,G),
}
where $b\coloneqq N\cot s-\tan s$ and $\sigma\coloneqq(\sin s)^{-2}$.

The following lemma is the analogue of \eqref{e:Wformulas} on $Z$.

\begin{lemma}\label{l:G2join}
For smooth function $F$ on $Z$, we have
\eq{\label{e:G2warped}
    \Gamma_2(F)=F_{ss}^2-b'F_s^2-\sigma'F_s\,L_XF+2\sigma\,\Gamma^X(F_s)+2\sigma'\,\Gamma^X(F,F_s)+\frac12\big(\sigma''+b\sigma'\big)\Gamma^X(F)+\sigma^2\,\Gamma_2^X(F),
}
where the subscript $s$ denotes the differentiation in $s$. Moreover, let $h$ be smooth on $X$ and set
\eq{
    W\coloneqq1+\sin s\,h(x), \qquad D\coloneqq N+2, \qquad \ell\coloneqq L_Xh+Nh.
}
For $z=\sin s$ we have
\eq{\label{e:LWjoin}
    LW=\frac\ell z-D\,z\,h,\qquad \Gamma(W)=(1-z^2)h^2+\Gamma^X(h),
}
and
\eq{\label{e:defectjoin}
    \Gamma_2(W)-\frac{(LW)^2}D-(D-1)\Gamma(W)=\frac1{z^2}\Big(\mathcal C_X(h)+\frac{2\ell^2}{ND}\Big),
}
where
\eq{
    \mathcal C_X(h)\coloneqq \Gamma_2^X(h)-\frac{(L_Xh)^2}N-(N-1)\Gamma^X(h).
}
\end{lemma}

\begin{proof}
By \eqref{e:LZ}, $\Gamma(F)=F_s^2+\sigma\Gamma^X(F)$. Using the product rule for $L_X$ and the fact that $L_X$ commutes with $\partial_s$, we obtain
\eq{
    \frac12L\Gamma(F)={}&F_{ss}^2+F_sF_{sss}+\frac12\sigma''\Gamma^X(F)+2\sigma'\Gamma^X(F,F_s)\\
    &+\sigma\Gamma^X(F_s)+\sigma\Gamma^X(F,F_{ss})+bF_sF_{ss}
    +\frac12b\sigma'\Gamma^X(F)\\
    &+b\sigma\Gamma^X(F,F_s)+\sigma F_sL_XF_s+\sigma\Gamma^X(F_s)+\frac12\sigma^2L_X\Gamma^X(F),
}
and
\eq{
    \Gamma(F,LF)={}&F_s\big(F_{sss}+b'F_s+bF_{ss}+\sigma'L_XF+\sigma L_XF_s\big)\\
    &+\sigma\Gamma^X(F,F_{ss})+\sigma b\,\Gamma^X(F,F_s)+\sigma^2\Gamma^X(F,L_XF).
}
Taking the difference gives \eqref{e:G2warped}. For $F=W$, write $S\coloneqq\sin s$ and $C\coloneqq\cos s$. Then $W_s=Ch$, $W_{ss}=-Sh$, $L_XW=S L_Xh$ and
\eq{
    \Gamma^X(W)&=S^2\Gamma^X(h),&\qquad \Gamma^X(W_s)&=C^2\Gamma^X(h),\\
    \Gamma^X(W,W_s)&=SC\Gamma^X(h),& \Gamma_2^X(W)&=S^2\Gamma_2^X(h).
}
Substituting into \eqref{e:LZ} gives \eqref{e:LWjoin}. To prove \eqref{e:defectjoin}, note that
\eq{
    b'=-\frac N{S^2}-\frac1{C^2},\qquad \sigma'=-\frac{2C}{S^3},\qquad
    \frac12(\sigma''+b\sigma')=\frac2{S^2}+\frac{(3-N)C^2}{S^4}.
}
It follows from \eqref{e:G2warped} that
\eq{
    S^2\,\Gamma_2(W)=\big(S^4+S^2+NC^2\big)h^2+2C^2h\,L_Xh+\big(2S^2+(1-N)C^2\big)\Gamma^X(h)+\Gamma_2^X(h).
}
We subtract $S^2\big(\frac{(LW)^2}D+(D-1)\Gamma(W)\big)$ from this expression. By \eqref{e:LWjoin}, $\frac{(LW)^2}D=\frac{\ell^2}{DS^2}-2\ell h+DS^2h^2$ and $(D-1)\Gamma(W)=(N+1)(C^2h^2+\Gamma^X(h))$. Using $C^2=1-S^2$ and $\ell=L_Xh+Nh$, we see that the terms in $S^2$ and $S^4$ cancel. Hence
\eq{  
    \Gamma_2^X(h)-(N-1)\Gamma^X(h)+2h\,L_Xh+Nh^2-\frac{\ell^2} D = \mathcal C_X(h)+\frac{(L_Xh+Nh)^2}N-\frac{\ell^2}D = \mathcal C_X(h)+\frac{2\ell^2}{ND},
}
as claimed.
\end{proof}

We now consider the equality case.

\begin{lemma}\label{l:licheq}
Let $(M^n,g,\mu)$ be a closed connected weighted manifold satisfying $\CD(N-1,N)$ with $N\ge n$. If $h\not\equiv0$ satisfies $Lh=-Nh$ and $\mathcal C(h)\equiv0$, then $N=n$ and $(M,g)$ is isometric to $\S^n$. Under this isometry $h=b\cdot\xi$ for some $b\ne0$. 

On the model interval, every $h\in C^2[0,\pi]$ satisfying $L_Nh=-Nh$ and $\mathcal C(h)\equiv0$ is a multiple of $\cos\theta$.
\end{lemma}

\begin{proof}
Suppose first that $N>n$. $\mathcal C(h)\equiv0$ implies that the three terms on the right-hand side of \eqref{e:C} all vanish. It follows that
\eq{
    \inner{\nabla\varphi}{\nabla h}=-\frac{N-n}n\Delta h.
}
Together with $Lh=-Nh$, we have
\eq{
    \Delta h=-nh, \qquad \inner{\nabla\varphi}{\nabla h}=(N-n)h.
}
Note that $h$ has a positive maximum, since $\int h\dmu=-\frac1N\int Lh\dmu=0$.. At a maximum point we have $\nabla h=0$, which contradicts the last identity. Thus $N=n$ and the weight is constant. Therefore $\Delta h=-nh$ and the trace-free Hessian of $h$ vanishes, hence $\nabla^2h=-hg$. Obata's theorem \cite{Obata1962} yields the isometry, under which $h=b\cdot\xi$.

On the model interval, $\mathcal C(h)=0$ implies $h''=h'\cot\theta$. Hence
\eq{
    h'=B\sin\theta, \qquad h=-B\cos\theta+C.
}
Since $L_N\cos\theta=-N\cos\theta$, the identity $L_Nh=-Nh$ implies $C=0$.
\end{proof}

On the model interval we also need regularity and positivity at the endpoints.

\begin{lemma}\label{l:modelreg}
Let $f$ be as in Theorem~\ref{t:modelcrit}. Then $f\in C^2[0,\pi]$ is strictly positive on $[0,\pi]$, is smooth on $(0,\pi)$ and satisfies $f'(0)=f'(\pi)=0$.
\end{lemma}

\begin{proof}
Set
\eq{\label{eq:G}
    G(t)\coloneqq\kappa^2t+\lambda t^{r-1}-\eta t^{q-1}, \qquad \lambda\coloneqq\frac{rE}{NJ}, \qquad \eta\coloneqq\frac{qE}{2H}.
}
The Euler--Lagrange equation then becomes
\eq{
    \int_0^\pi\big(f'\psi'+G(f)\psi\big)\sin^{N-1}\theta\,\rd\theta=0\qquad\text{for every }\psi\in H^1(\nu_N).
}
By Lemma~\ref{l:modelembed}, we have $G(f)\in L^1(\nu_N)$. Testing with $\psi\in C_c^\infty(0,\pi)$ gives
\eq{
    (\sin^{N-1}(\theta) f')'=\sin^{N-1}(\theta) G(f).
}
Hence $\sin^{N-1}(\theta) f'$ is absolutely continuous and has finite limits at both endpoints.

Choose a Lipschitz test function that is equal to $1$ near $0$ and equal to $0$ near $\pi$. Integrating by parts on $(\theta_1,\pi)$ and letting $\theta_1\to0$, we obtain
\eq{\label{eq:zero_limit}
    \lim_{\theta\to0}\sin^{N-1}(\theta) f'(\theta)=0.
}
The same argument gives zero limit at $\pi$, namely
\eq{\label{eq:zero_limit_pi}
    \lim_{\theta\to\pi}\sin^{N-1}(\theta) f'(\theta)=0.
}
In particular,
\eq{\label{e:volterra}
    f'(\theta)=\sin^{1-N}\theta\int_0^\theta\sin^{N-1}t\;G(f(t))\,\rd t.
}
If $f\in L^p(\nu_N)$ for some $p\ge q$, then $G(f)\in L^{\frac{p}{q-1}}(\nu_N)$. Using \eqref{e:volterra} and H\"older's inequality, we have
\eq{
    \abs{f'(\theta)}\le C\theta^{1-\frac{N(q-1)}{p}} \qquad\text{near }\quad \theta=0.
}
Therefore $f\in L^{p_1}(\nu_N)$ around $0$ whenever $\frac1{p_1}>\frac{q-1}p-\frac2N$. Similarly, using \eqref{eq:zero_limit_pi}, the same bound holds around $\pi$.

We now start with $p=q$. When $\frac{q-1}p\ge\frac2N$, we may apply the previous estimate with $\frac1{p_1}=\frac{q-1}p-\frac2N+\delta$ for small $\delta>0$.
The affine map
\eq{
    x\mapsto(q-1)x-\frac2N+\delta
}
has slope $q-1>1$, and the fixed point tends to $\frac{N-1}{2N}>\frac 1 q$ as $\delta\to 0$. Hence within finitely many steps we reach an exponent $p$ such that $\frac{q-1}p<\frac2N$. Then the bound for $f'$ is integrable at both endpoints, hence $f$ extends continuously to $[0,\pi]$ and is bounded.

It follows from \eqref{e:volterra} that
\eq{
    f'(\theta)=\frac{G(f(0))}N\theta+o(\theta) \qquad\text{as}\quad \theta\to0.
}
Therefore
\eq{
    f''(\theta)=G(f(\theta))-(N-1)\cot\theta\,f'(\theta) \to \frac{G(f(0))}{N}\qquad\text{as}\quad \theta\to0.
}
The same computation at $\pi$ shows that $f\in C^2[0,\pi]$ and $f'(0)=f'(\pi)=0$.

Since $r-1>1$ and $q-1>1$, by definition \eqref{eq:G} we have $G\in C^1([0,\infty))$ and $G(0)=0$. If $f(x_0)=0$ for some interior point $x_0$, then we also have $f'(x_0)=0$ since $f$ is nonnegative. Then uniqueness of ODE implies $f\equiv0$, which is a contradiction. Suppose instead that $f(0)=0$. Since $\abs{G(f)}\le Cf$, \eqref{e:volterra} implies
\eq{\label{eq:f_and_theta}
    f(\theta)\le\int_0^\theta\abs{f'(t)}\rd t\le C\theta^2\max_{[0,\theta]}f.
}
Taking the maximum over $[0,\theta]$, \eqref{eq:f_and_theta} gives $f\equiv0$ on $[0,\theta]$ for small $\theta>0$, which contradicts the previous case. The same argument applies at $\pi$. Hence $f>0$ on $[0,\pi]$, and the equation implies desired smoothness in the interior.
\end{proof}

We now prove the last part of Theorem~\ref{t:CD} together with Theorem~\ref{t:modelcrit}.

\begin{proof}[Proof of Theorem~\ref{t:CD}(iii) and Theorem~\ref{t:modelcrit}]
Choose $X=M$ with $K=N-1$, or choose $X$ to be the model interval with measure $\nu_N$. On $M$, the critical point $f$ is smooth and strictly positive. On the model interval, we use Lemma~\ref{l:modelreg}. Let $\lambda$ and $\eta$ be the multipliers in the Euler--Lagrange equation, and $v\coloneqq f^{-1/\kappa}$ and $c\coloneqq\lambda/\kappa$.

The proof of Lemma~\ref{l:pressure} applies with $\Delta$ replaced by $L_X$. On the model interval, the boundary terms vanish because $v'$ is bounded and $\sin^{N-1}\theta$ vanishes at both endpoints. By homogeneity we may assume $c=1$. Set $h\coloneqq v-1$, $\ell\coloneqq L_Xh+Nh$ and $\Lambda\coloneqq\frac\eta\kappa-\frac{N+1}2$. Then
\eq{\label{e:pressure-hN}
    \frac{N+1}2\big(\Gamma^X(h)+h^2\big)=v\,\ell-\Lambda,\qquad \int_Xv^{-N}\,\ell\,\rd\mu_X=0.
}
Denote $W\coloneqq1+\sin s\,h$ on $Z$. Since $W\ge\min\{1,\min v\}>0$, we may apply the weighted divergence identity to $W$. Note that Lemma~\ref{l:G2join} implies \eqref{e:LWjoin} and \eqref{e:defectjoin}. Combining \eqref{e:LWjoin}, \eqref{e:pressure-hN} and the expression of $\mathcal A$ in Lemma~\ref{l:obataG} (with $D=N+2$), as in the proof of Lemma~\ref{l:liftW}, we have
\eq{\label{e:YliftN}
    \mathcal A-e_0=\ell\Big(\frac1z-1-\frac v{N+1}\Big),\qquad e_0\coloneqq \frac{(N+2)\,\eta}{(N+1)\,\kappa}.
}

We now integrate \eqref{e:obataG}. Note that
\eq{\label{eq:note_that}
    W^{-D}\Gamma(\mathcal A,W)=\divg_\mu\big((\mathcal A-e_0)W^{-D}\nabla W\big)-(\mathcal A-e_0)W^{-D-1}\big(W\,LW-D\,\Gamma(W)\big).
}
We integrate over $Z_{\varepsilon,\delta}\coloneqq[\varepsilon,\frac\pi2-\delta]\times X_\delta$, where $X_\delta=M$ if $X=M$, and $X_\delta=[\delta,\pi-\delta]$ on the model interval. Combining \eqref{eq:note_that} and \eqref{e:obataG}, we have  
$$\divg_\mu Y=W^{1-D}\big[\Gamma_2(W)-\frac{(LW)^2}D-(D-1)\Gamma(W)\big]-\frac{D-1}D(\mathcal A-e_0)W^{-D-1}\big(W\,LW-D\,\Gamma(W)\big),$$ where  
\eq{
    Y\coloneqq W^{1-D}V-\frac{D-1}D(\mathcal A-e_0)W^{-D}\nabla W.}
We then apply the divergence theorem on
$Z_{\varepsilon,\delta}$. By \eqref{e:LWjoin} and \eqref{e:YliftN}, we have
\eq{
    \abs{LW}+\abs{\mathcal A-e_0}\le \frac{C}{z},
}
while $\partial_sW$ and $\partial_s\Gamma(W)$ are bounded. Hence $\abs{Y_s}\le C/z$. It follows that
\eq{
    \int_{\{\epsilon\}\times X_\delta}\langle Y,\nu\rangle\,\rd\sigma_\mu=O(\varepsilon^{N-1}), \qquad \int_{\{\frac{\pi}{2}-\epsilon\}\times X_\delta}\langle Y,\nu\rangle\,\rd\sigma_\mu=O(\delta).
}
On the model interval there are also boundary terms at $\theta=\delta,\pi-\delta$, which are bounded by $C_\varepsilon\sin^{N-1}\delta$, since $h\in C^2[0,\pi]$ and $h'=O(\sin\theta)$. The volume integrands are $O(z^{-2})$ uniformly in the base point, and $z^{-2}$ is integrable against $z^N\rd z$ for $N>1$. Letting first $\delta\to0$ and then $\varepsilon\to0$, we obtain
\eq{
   & \int_ZW^{1-D}\Big[\Gamma_2(W)-\frac{(LW)^2}D-(D-1)\Gamma(W)\Big]\rd\mu_Z\\
   &=\frac{D-1}D\int_Z(\mathcal A-e_0)W^{-D-1}\big(W\,LW-D\,\Gamma(W)\big)\rd\mu_Z.}
Combining \eqref{e:defectjoin}, \eqref{e:LWjoin}, \eqref{e:YliftN} and \eqref{e:pressure-hN}, and integrating in $z$ against $(N+1)z^N\rd z$ (Appendix~\ref{s:appB}), we obtain the weighted form of \eqref{e:crit-identity}, namely
\eq{\label{e:crit-identityN}
    \int_X\Big(A_N(v)\,\mathcal C_X(h)+B_N(v)\,\ell^2\Big)\rd\mu_X=\frac{2\Lambda}{N(N+1)}\int_Xv^{-N}\ell\,\rd\mu_X,
}
where
\eq{
    A_N(v)\coloneqq \frac{(N+1)(v+N-1)}{N(N-1)\,v^N},\qquad B_N(v)\coloneqq \frac{(N-1)v+N+1}{N^2(N+1)\,v^N}.}
By \eqref{e:pressure-hN}, the right-hand side of \eqref{e:crit-identityN} vanishes. Both $A_N(v)$ and $B_N(v)$ are positive since $v>0$ and $N>1$. Moreover, by Lemma~\ref{l:Bochner} we have $\mathcal C_X(h)\ge0$. Since both integrands are continuous, we obtain
\eq{
    \mathcal C_X(h)\equiv0, \qquad \ell=L_Xh+Nh\equiv0.}
If $h\equiv0$, then $f$ is constant. If $h\not\equiv0$ on $M$, Lemma~\ref{l:licheq} yields $N=n$ and an isometry of $(M,g)$ with $\S^n$ under which $v=1+b\cdot\xi$. On the model interval the same lemma implies $v=1+B\cos\theta$. The positivity of $v$ gives $\abs{b}<1$ and $\abs{B}<1$, respectively. Restoring $c$ gives the claimed forms of $f$. For $X=M$, Lemma~\ref{l:scaling} yields the result for the original metric.
\end{proof}

\begin{remark}
We expect that the method presented here also applies to metric measure spaces. 
\end{remark}

\section{Consequences and applications}\label{s:consequences}

In this section, we show some direct consequences of the GN inequalities. We first prove Corollary~\ref{c:ricci} and Corollary~~\ref{c:family}, and see how the sharp constant depends on the radius of the sphere. We then study the linearization of \eqref{e:GNKN} at constant functions, and deduce the logarithmic Sobolev version and Euclidean version as limits. Finally we give a dual version for potentials.

\begin{proof}[Proof of Corollary~\ref{c:ricci}]
We apply Theorem~\ref{t:CD} to $\varphi=0$, $N=n$ and $K=n-1$. Multiplying \eqref{e:GNKN} by $\abs{M}^{1+2/n}$ implies the inequality in terms of Riemannian volume. 

By Bishop's volume comparison, we have $\abs{M}\le\omega_n$, and equality holds only for the unit round sphere. The claim on nonconstant extremals now follows from Theorem~\ref{t:CD}(ii).
\end{proof}

\begin{example}\label{ex:RPn}
The real projective space $\mathbb{RP}^n$ (equipped with the standard metric) satisfies
\eq{
    \Ric=(n-1)g,  \qquad {\rm Vol}(\mathbb{RP}^n)=\frac{1}{2}\omega_n.
}
With normalized volume, the analogue of \eqref{e:GNsphere} on $\mathbb{RP}^n$ has sharp constant $\kappa^2$. By Theorem
\ref{t:CD} (ii), equality is attained only by constants.

More generally, let $(M^n,g)$ be closed and connected maniofld 
with $\Ric\ge(n-1)g$, and define $Q$ by using normalized volume on $M$.
For every  nonconstant function $\zeta$ on $M$, we have 
\eq{
    Q(1+\varepsilon\zeta)\to\kappa^2 \qquad\text{as}\quad \varepsilon\to0.
}
Hence the infimum of $Q$ over nonconstant functions is $\kappa^2$.
By Theorem \ref{t:CD} (ii), the infimum is achieved  if and only if $M$ is
isometric to the round sphere $\S^n$.
\end{example}

We now fix $\kappa^2$ and vary the radius of the sphere.

\begin{proposition}\label{p:large}
Let $\S^n(R)$ be the round sphere of radius $R>1$, and let $N=n$ in \eqref{e:aqr}. Then
\eq{
    \inf_{u\ne0}\frac{\big(\fint_{\S^n(R)}\abs{\nabla u}^2+\kappa^2\fint_{\S^n(R)} u^2\big)\big(\fint_{\S^n(R)}\abs{u}^r\big)^{2/n}}{\fint_{\S^n(R)}\abs{u}^q}=\frac{\kappa^2}{R^2}.
}
Moreover, the infimum cannot be attained by nonzero $u\in H^1(\S^n(R))$.
\end{proposition}

\begin{proof}
Identify $\S^n(R)$ with $\S^n$ by the dilation $x\mapsto x/R$. This preserves normalized volume, and
\eq{
    \abs{\nabla u}^2_{\S^n(R)}=R^{-2}\abs{\nabla u}^2_{\S^n},
}
and the quotient on $\S^n(R)$ becomes
\eq{
    R^{-2}Q(u)+\kappa^2(1-R^{-2})\,\mathcal B(u),
    \qquad
    \mathcal B(u)\coloneqq \frac{(\fint u^2)(\fint\abs{u}^r)^{2/n}}{\fint\abs{u}^q}>0,
}
where $Q$ is the quotient on the unit sphere $\S^n$. Since $Q(u)\ge\kappa^2$ and $R>1$, the quotient on $\S^n(R)$ is strictly larger than $\kappa^2/R^2$ for every $u\ne0$.

For the reverse, choose $u_t\coloneqq(1-t\xi_{n+1})^{-\kappa}$ with $0<t<1$. By Lemma~\ref{l:bubble}, we have
\eq{
    Q(u_t)=\kappa^2, \qquad \fint u_t^r=(1-t^2)^{-\frac{n}{2}}, \qquad \fint u_t^q=(1-t^2)^{-\frac{n+2}{2}}.
}
Writing $\xi_{n+1}=\frac{y+t}{1+ty}$, we have
\eq{
    \fint u_t^2=(1-t^2)^{\frac{2-n}{2}}\fint(1+t\xi_{n+1})^{-1}.
}
Hence by dominated convergence
\eq{
    \mathcal B(u_t)=\fint_{\S^n}\frac{1-t^2}{1+t\xi_{n+1}}\to0\qquad \text{as}\quad t\to1.
}
In fact, the integrand is bounded by $1+t$ and goes to zero away from $\xi_{n+1}=-1$. Hence the quotient on $\S^n(R)$ goes to $\kappa^2/R^2$.
\end{proof}

The sphere $\S^n(R)$ satisfies $\CD(\frac{n-1}{R^2},n)$. The coefficient in Theorem~\ref{t:CD} is therefore $\frac{(n-1)^2}{4R^2}$, and constants attain equality for this choice.

\begin{proof}[Proof of Corollary~\ref{c:family}]
With $\varphi=0$, the unit round sphere satisfies $\CD(n-1,N)$ for every $N\ge n$. Both the inequality and the assertion about equality for $N>n$ follow from Theorem~\ref{t:CD} with $K=n-1$.

Suppose $1<N<n$. Choose a nonnegative function $\zeta\in C^\infty_c(\R^n)$ with $\zeta\not\equiv0$. In normal coordinates at a point of $\S^n$, we set $u_\varepsilon(x)\coloneqq\zeta(x/\varepsilon)$ and extend $u_\varepsilon$ by zero outside the chart. For small enough  $\varepsilon>0$, we have
\eq{
    \fint\abs{\nabla u_\varepsilon}^2=O(\varepsilon^{n-2}),\qquad
    \fint u_\varepsilon^p=c_p\varepsilon^n(1+o(1)),\ c_p>0,
    \qquad p\in\Big\{2,\frac{2N}{N-1},\frac{2(N+1)}{N-1}\Big\}.
}
Hence the quotient is $O(\varepsilon^{2n/N-2})$, which goes to zero as $\varepsilon\to0$. The same argument rules out a positive lower bound for the quotient on any closed $n$-dimensional manifold.
\end{proof}

Next, we linearize \eqref{e:GNKN} at a constant. Let $X$ be a closed weighted manifold as in Theorem~\ref{t:CD}. In both cases we denote by $\mu$ the probability measure, and set
\eq{\label{eq:mathcal_D}
    \mathcal D(u)\coloneqq \int\abs{u}^q-\Big(\int u^2\Big)\Big(\int\abs{u}^r\Big)^{\frac{2}{N}}.
}
By H\"older's inequality, $\mathcal D(u)\ge0$, with equality if and only if $\abs{u}$ is constant almost everywhere. Denote the first eigenvalue by
\eq{
    \lambda_1(-L)\coloneqq \inf\Big\{\frac{\int\abs{\nabla g}^2}{\int g^2}:\ 0\ne g\in W^{1,2}(X),\ \int g\,\rd\mu=0\Big\}.
}
We rewrite \eqref{e:GNKN} as
\eq{
    \Big(\int\abs{\nabla u}^2\Big)\Big(\int\abs{u}^r\Big)^{\frac{2}{N}}\ge\frac{K(N-1)}4\,\mathcal D(u).
}

\begin{proposition}\label{p:lich}
(1) For every bounded $g$ with $\int g=0$, we have
\eq{\label{eq:prop5.3}
    \mathcal D(1+\varepsilon g)=\frac{4N}{(N-1)^2}\varepsilon^2\int g^2+O(\varepsilon^3).
}

(2) The second variation of \eqref{e:GNKN} at constants is equivalent to
\eq{\label{eq:Lich}
    \lambda_1(-L)\ge\frac{KN}{N-1}.
}
In particular, \eqref{e:GNKN} implies \eqref{eq:Lich}.

(3) The coefficient $\frac{K(N-1)}4$ on both sides of \eqref{e:GNKN} is optimal in the class of $\CD(K,N)$ probability spaces.

(4) Suppose $\lambda_1(-L)>\frac{KN}{N-1}$. If
\eq{
    \frac{K(N-1)}4<k<\frac{(N-1)^2}{4N}\lambda_1(-L),
}
then \eqref{e:GNKN} holds (with $\frac{K(N-1)}4$ replaced by $k$ on both sides) for $u$ in a small $L^\infty$-neighborhood of each nonzero constant. If
\eq{
    k>\frac{(N-1)^2}{4N}\lambda_1(-L),
}
then the inequality with coefficient $k$ fails arbitrarily close to each nonzero constant.
\end{proposition}

\begin{proof}
(1) Set $u\coloneqq1+\varepsilon g$. Since $\int g=0$, one can compute
\eq{
    \int\abs{u}^q&=1+\frac{q(q-1)}2\varepsilon^2\int g^2+O(\varepsilon^3),\\
    \int u^2&=1+\varepsilon^2\int g^2,\\
    \Big(\int\abs{u}^r\Big)^{\frac{2}{N}}&=1+\frac{r(r-1)}N\varepsilon^2\int g^2+O(\varepsilon^3).
}
Combining with \eqref{eq:mathcal_D} proves \eqref{eq:prop5.3}.

(2) If in addition $g\in W^{1,2}(X)$, then we have 
\eq{
    \Big(\int\abs{\nabla u}^2\Big)\Big(\int\abs{u}^r\Big)^{\frac{2}{N}}=\varepsilon^2\int\abs{\nabla g}^2+O(\varepsilon^3).
}
Comparing $O(\varepsilon^2)$ terms in \eqref{e:GNKN}, we see that
\eq{
    \int\abs{\nabla g}^2\ge\frac{4N}{(N-1)^2}\frac{K(N-1)}4\int g^2=\frac{KN}{N-1}\int g^2,
}
for every bounded $g\in W^{1,2}(X)$ with $\int g=0$. It follows that
\eq{
    g_M\coloneqq T_Mg-\int T_Mg, \qquad T_Mg\coloneqq\max\{-M,\min\{g,M\}\}
}
is bounded, and
\eq{
    \fint g_M=0, \qquad \int\abs{\nabla g_M}^2\le\int\abs{\nabla g}^2,
}
and $g_M\to g$ in $L^2$ as $M\to\infty$. Hence \eqref{eq:Lich} follows. 

Conversely, \eqref{eq:Lich} makes the $O(\varepsilon^2)$ term nonnegative.

(3) Set $a\coloneqq\sqrt{K/(N-1)}$. On the model interval $[0,\pi/a]$ with density proportional to $\sin^{N-1}(a\rho)$, we choose
\eq{
    u(\rho)\coloneqq(A+B\cos(a\rho))^{-\kappa}, \qquad A>\abs{B}>0.
}
By Theorem~\ref{t:model} and Lemma~\ref{l:scaling}, $u$ attains equality in \eqref{e:GNKN}. Since $\mathcal D(u)>0$, the inequality fails if we strictly increase $\frac{K(N-1)}4$ on both sides. For integer $N\ge2$, one may also choose a nonconstant extremal on the round sphere of radius $1/a$.

(4) By homogeneity we may assume that $u=1+h$ with $\int h=0$ and $\norm{h}_\infty$ is small enough. In fact, if $u=c(1+\tilde h)$ with $c\ne0$ and $\norm{\tilde h}_\infty\le\delta\le\frac13$, then
\eq{
    \fint u=1+h, \qquad \int h=0, \qquad \norm{h}_\infty\le3\delta.
}
Taylor's expansion then implies
\eq{
    \mathcal D(1+h)\le\Big(\frac{4N}{(N-1)^2}+O(\norm{h}_\infty)\Big)\int h^2.
}
By Jensen's inequality, we have $\int\abs{u}^r\ge1$. Since $\int\abs{\nabla h}^2\ge\lambda_1(-L)\int h^2$, the upper bound on $k$ implies the local inequality for $\norm{h}_\infty$ small enough. 

Conversely, suppose
\eq{
    k>\frac{(N-1)^2}{4N}\lambda_1(-L).
}
By definition of $\lambda_1(-L)$, there exists a bounded $g\in W^{1,2}(X)$ with $\int g=0$ such that
\eq{
    \int\abs{\nabla g}^2<\frac{4Nk}{(N-1)^2}\int g^2.
}
The expansions in (1) and (2) show that $1+\varepsilon g$ violates the inequality with coefficient $k$ for all sufficiently small $\varepsilon\ne0$. Homogeneity implies the same conclusion near every nonzero constant.
\end{proof}

Letting the dimension or the radius go to infinity, we recover the logarithmic Sobolev inequality of Bakry and \'Emery \cite{BakryEmery} and the Euclidean Gagliardo--Nirenberg inequality of del~Pino and Dolbeault \cite{DPD}, respectively.

\begin{corollary}\label{c:limits}
(1) Let $(M,g,\mu)$ be a closed weighted $\CD(K,N_0)$ manifold with $K>0$. Letting $N\to\infty$ in \eqref{e:GNKN} yields the Bakry--\'Emery logarithmic Sobolev inequality
\eq{
    \int u^2\log u^2\dmu-\Big(\int u^2\dmu\Big)\log\int u^2\dmu\ \le\ \frac2K\int\abs{\nabla u}^2\dmu.
}

(2) On $\S^n(R)$, choose $N=n\ge2$ and $K=\frac{n-1}{R^2}$. Letting $R\to\infty$ in \eqref{e:GNKN} yields the sharp Euclidean inequality \eqref{e:DPD} with $p=\frac{n+1}{n-1}$, i.e.
\eq{
    \frac{(n-1)^2}4\,\omega_n^{\frac{2}{n}}\int_{\R^n}\abs{u}^{\frac{2(n+1)}{n-1}}\ \le\ \Big(\int_{\R^n}\abs{u}^{\frac{2n}{n-1}}\Big)^{\frac{2}{n}}\int_{\R^n}\abs{\nabla u}^2.
}
Equality holds for $u(x)=(1+\abs{x}^2)^{-(n-1)/2}$.
\end{corollary}

\begin{proof}
(1) Note that the condition $\CD(K,N_0)$ implies $\CD(K,N)$ for every $N\ge N_0$. First we choose a bounded $u\in H^1(M)$ and normalize it by $\int u^2\dmu=1$. Set
\eq{
    \delta\coloneqq\frac{1}{N-1}, \qquad E\coloneqq\int u^2\log u^2\dmu.
}
Since $r=2+2\delta$ and $q=2+4\delta$, we have
\eq{
    \int\abs{u}^r=1+\delta E+O(\delta^2),\qquad
    \int\abs{u}^q=1+2\delta E+O(\delta^2).
}
In particular,
\eq{
    \Big(\int\abs{u}^r\Big)^{-\frac{2}{N}}=1+O(\delta^2).
}
It follows from \eqref{e:GNKN} that
\eq{
    \int\abs{\nabla u}^2\dmu\ge\frac K{4\delta}\Big[\int\abs{u}^q\,\Big(\int\abs{u}^r\Big)^{-\frac{2}{N}}-1\Big]
    =\frac{K}{2}E+O(\delta).
}
Letting $\delta\to0$ proves (1) for bounded $u$ of unit $L^2$ norm. The general case follows from homogeneity and monotone convergence.

(2) Given $u\in C_c^\infty(\R^n)$, use normal coordinates at a point of $\S^n(R)$ to regard $u$ as a function on the sphere for large $R$. Apply Theorem~\ref{t:CD} with $K_R\coloneqq\frac{n-1}{R^2}$ and multiply \eqref{e:GNKN} by $(R^n\omega_n)^{1+2/n}$. In terms of Riemannian volume, the right-hand side becomes
\eq{
    \frac{K_R(n-1)}4(R^n\omega_n)^{\frac{2}{n}}\int\abs{u}^q
    =\frac{(n-1)^2}4\,\omega_n^{\frac{2}{n}}\int\abs{u}^q.
}
On the left-hand side, the coefficient of the zeroth order term goes to zero. Since the metric in normal coordinates converges to the Euclidean metric on ${\rm supp}(u)$, we obtain the desired inequality as $R\to\infty$. 

The function $u(x)=(1+\abs{x}^2)^{-(n-1)/2}$ can be approximated by compactly supported smooth functions in the norms appearing in the inequality. A direct computation gives equality for this $u$, which shows the constant is sharp. For the classification of all extremals, we refer to \cite{DPD}.
\end{proof}

We conclude the paper with a dual formulation of \eqref{e:GNKN}.

\begin{corollary}\label{c:dual}
Under the hypotheses of Theorem~\ref{t:CD}, set $k_0\coloneqq\frac{K(N-1)}4$. For every nonnegative $V\in L^{\frac{N+1}2}$ and every $u\in W^{1,2}$, we have
\eq{
    \int\big(\abs{\nabla u}^2+k_0 u^2-Vu^2\big)
    \ \ge\ -C_N\,k_0^{-\frac{N-1}2}\,\norm{V}_{\frac{N+1}2}^{\frac{N+1}2}\,\norm{u}_r^2,
}
where $C_N\coloneqq\frac2{N+1}\big(\frac{N-1}{N+1}\big)^{\frac{N-1}2}$. Equality holds when $u$ is constant and $V\equiv k_0\frac{N+1}{N-1}$. Conversely, if the estimate holds for every such $V$, then \eqref{e:GNKN} holds.
\end{corollary}

\begin{proof}
Set $\mathcal E\coloneqq\int(\abs{\nabla u}^2+k_0u^2)$ and $J(u)\coloneqq\int\abs{u}^r$. By H\"older's inequality and \eqref{e:GNKN},
\eq{
    \int Vu^2
    \le\norm{V}_{\frac{N+1}2}\Big(\int\abs{u}^q\Big)^{\theta}
    \le\norm{V}_{\frac{N+1}2}\Big(\frac{\mathcal E\,J(u)^{\frac{2}{N}}}{k_0}\Big)^\theta,
    \qquad\theta\coloneqq \frac{N-1}{N+1}.
}
It is easy to see that the minimum of $X-cX^\theta$ over $X\ge0$ is $-(1-\theta)\theta^{\theta/(1-\theta)}c^{1/(1-\theta)}$. Applying this bound with $X=\mathcal E$ and using $J(u)^{(N-1)/N}=\norm{u}_r^2$ yield the estimate.

For the converse, choose $V=c\abs{u}^{q-2}$ and optimize over $c>0$, then we have  \eqref{e:GNKN}.
\end{proof}

On a closed weighted manifold, we have
\eq{
    \lambda_1(-L+k_0-V) = \inf_{u\ne0}\frac{\int(\abs{\nabla u}^2+(k_0-V)u^2)}{\int u^2}.
}
Since $\norm{u}_r\ge\norm{u}_2$, dividing the bound in Corollary~\ref{c:dual} by $\norm{u}_2^2$ leaves the factor $\norm{u}_r^2/\norm{u}_2^2$ on the right-hand side. The estimate itself therefore provides no uniform lower bound for the Rayleigh quotient.

\appendix
 
\section{The integrals in \texorpdfstring{$z$}{z}}\label{s:appB}
In this Appendix, we compute the integrals in $z$ that imply  \eqref{e:crit-identity} and \eqref{e:crit-identityN} in the proofs of Theorems~\ref{t:sphere}(iii) and~\ref{t:CD}(iii). 

Let $D\coloneqq N+2$ with $N>1$. In particular, on $\S^n$, $N=n$ and $D=m$. Fix a point of the base and write $v=1+h>0$ and $W=1+zh$. On $\S^n$, we choose $L=\Delta$ and $\Gamma(h)=\abs{\nabla h}^2$. Set
\eq{
    \alpha\coloneqq \frac{Dv}{N+1},
    \qquad
    A_N(v)\coloneqq \frac{(N+1)(v+N-1)}{N(N-1)v^N},
    \qquad
    B_N(v)\coloneqq \frac{(N-1)v+N+1}{N^2(N+1)v^N}.
}
Writing $t\coloneqq z/W$, we have
\eq{
    z=\frac{t}{1-ht}, \qquad W=\frac1{1-ht}, \qquad \rd z=W^2\rd t.
}
As $z$ varies from $0$ to $1$, $t$ goes from $0$ to $1/v$. Hence
\eq{
    z^NW^{-N-j}\rd z=t^N\,(1-ht)^{j-2}\,\rd t, \qquad\forall\,j.
}

By \eqref{e:Wformulas} on $\S^n$ and \eqref{e:defectjoin} on the weighted case, the integrand on the left-hand side of the integrated divergence identity becomes
\eq{
    W^{-N-1}z^{-2}\big(\mathcal C+\frac{2\ell^2}{ND}\big),
}
where $\mathcal C=\abs{\mathring A}^2$ on $\S^n$ and $\mathcal C=\mathcal C_X(h)$ in the weighted case. Hence
\eq{
    (N+1)\int_0^1z^{N-2}W^{-N-1}\rd z
    &=(N+1)\int_0^{1/v}t^{N-2}(1-ht)\,\rd t\\
    &=(N+1)\Big(\frac{v^{1-N}}{N-1}-\frac{h\,v^{-N}}N\Big)
    =A_N(v).
}
Integration in $z$ gives $A_N(v)\big(\mathcal C+\frac{2\ell^2}{ND}\big)$ on the left-hand side.

On the right-hand side we use \eqref{e:Ylift} on $\S^n$ and \eqref{e:YliftN} on the weighted case. Note that $\frac{1}{z}=\frac{1}{t}-h$, hence
\eq{
    \mathcal A-e_0
    =\ell\Big(\frac1t-h-1-\frac v{N+1}\Big)
    =\ell\Big(\frac1t-\alpha\Big).
}
Using \eqref{e:pressure-h} and \eqref{e:pressure-hN} we obtain $\frac2{N+1}(v\ell-\Lambda)-h^2$ for the squared gradient of $h$ on the base. Combining with \eqref{e:Wformulas} or \eqref{e:LWjoin} and using $z^2=t^2W^2$, we have
\eq{
    WLW-D\,\Gamma(W)
    &=\frac\ell t-\frac{Dht}{(1-ht)^2}+\frac{Dh^2t^2}{(1-ht)^2}-\frac{2D}{N+1}(v\ell-\Lambda)
    \\&=\ell\Big(\frac1t-2\alpha\Big)-\frac{Dht}{1-ht}+\frac{2D\Lambda}{N+1}.
}

It remains to integrate the product of $\mathcal A-e_0$ and $W\,LW-D\Gamma(W)$ against measure
\eq{
    \frac{D-1}D(N+1)z^NW^{-N-3}\,\rd z.
}
Using $z^NW^{-N-3}\rd z=t^N(1-ht)\,\rd t$, we have
\eq{
    \int_0^{1/v}t^N(1-\alpha t)\,\rd t
    &=\frac{v^{-N-1}}{N+1}-\frac{\alpha\,v^{-N-2}}{N+2}=0,\\
    \int_0^{1/v}t^{N-1}(1-ht)(1-\alpha t)\,\rd t
    &=\frac1{N(N+1)^2v^N},
}
and
\eq{
    &\int_0^{1/v}t^{N-2}(1-ht)(1-\alpha t)(1-2\alpha t)\,\rd t\\
    &=\frac{1}{(N-1)v^{N-1}}-\frac{h+3\alpha}{Nv^N}
    +\frac{3h\alpha+2\alpha^2}{(N+1)v^{N+1}}-\frac{2h\alpha^2}{(N+2)v^{N+2}}\\
    &=\frac{2A_N(v)}{N(N+1)^2}-\frac{D\,B_N(v)}{(N+1)^2}.
}
In the term containing $-Dht/(1-ht)$, the denominator cancels the factor $1-ht$ in the measure, hence it vanishes as the first integral. The other two terms give
\eq{
    &\frac{(N+1)^2}{D}\,\ell\Big[\ell\Big(\frac{2A_N(v)}{N(N+1)^2}-\frac{D\,B_N(v)}{(N+1)^2}\Big)
    +\frac{2D\Lambda}{N+1}\cdot\frac{1}{N(N+1)^2v^N}\Big]\\
    &=\Big(\frac{2A_N(v)}{ND}-B_N(v)\Big)\ell^2+\frac{2\Lambda}{N(N+1)}\,v^{-N}\ell.
}
Subtracting this expression from the left-hand side and integrating over the base yields \eqref{e:crit-identity} on $\S^n$ and \eqref{e:crit-identityN} in the weighted case. All the integrals converge for $N>1$, and $A_N(v)$ and $B_N(v)$ are positive for $v>0$.

\bigskip

\noindent\textbf{Acknowledgements.} This work was supported in part by IRTG 3132 of the German Research Foundation. M.Z. received partial support from the Key Program of the National Natural Science Foundation of China (grant nos.~12331002 and 12531002).

\bigskip 

\noindent\textbf{AI disclosure.} The authors proposed the idea of using the spherical lift. Claude Opus 5.5 (Anthropic) carried out computations and suggested the main idea of the classification of nonnegative critical points. All proofs were checked by the authors, who take full responsibility for the paper.

\printbibliography

\end{document}